\documentclass[11pt,letterpaper]{article}
\usepackage[margin=1in,headheight=15pt]{geometry}
\ifdefined\pdftexversion
  \usepackage[T1]{fontenc}
  \usepackage{lmodern}
\fi
\usepackage{amsmath,amssymb,amsthm,booktabs,xcolor}
\definecolor{azul}{RGB}{20,67,99}
\definecolor{verde}{RGB}{12,100,95}
\usepackage[colorlinks=true,linkcolor=azul,citecolor=verde,urlcolor=verde]{hyperref}
\title{A gap above one third in the balance constants of finite posets}
\author{Andres Aguilera}
\hypersetup{pdftitle={A gap above one third in the balance constants of finite posets},pdfauthor={Andres Aguilera}}
\newtheorem{teo}{Theorem}
\newtheorem{lema}{Lemma}[section]
\newtheorem{prop}[lema]{Proposition}

\newcommand{\eps}{\epsilon}
\newcommand{\E}{\mathbb E}
\newcommand{\PP}{\mathbb P}
\newcommand{\ind}{\mathbf 1}
\newcommand{\pos}[1]{(#1)_+}
\newcommand{\code}[1]{\texttt{\detokenize{#1}}}
\newcommand{\pred}{\mathrel{\prec}}
\newcommand{\dd}{\,\mathrm d}

\begin{document}
\setlength{\abovedisplayskip}{7pt plus2pt minus3pt}
\setlength{\belowdisplayskip}{7pt plus2pt minus3pt}
\setlength{\abovedisplayshortskip}{2pt plus2pt}
\setlength{\belowdisplayshortskip}{4pt plus2pt minus2pt}
{\raggedright\color{azul}\Huge\bfseries A gap above one third in the\\balance constants of finite posets\par}
\vspace{.75em}
\noindent{\large\bfseries Andres Aguilera}\hfill {\small 16 December 2026}\par
\vspace{.25em}
\noindent{\small Independent Researcher \quad $\cdot$ \quad \href{https://orcid.org/0009-0006-3160-0684}{ORCID 0009-0006-3160-0684}}\par
\vspace{.35em}
\noindent\textcolor{azul}{\rule{\linewidth}{.8pt}}

\noindent\textbf{Abstract.}
Let $P$ be a finite poset that is not a chain. In a uniformly random
linear extension of $P$, write $p(x,y)$ for the probability that
$x$ precedes $y$. The balance constant is
$\delta(P)=\max_{x\ne y}\min\{p(x,y),p(y,x)\}$.
We prove that $\delta(P)=1/3$ precisely when $P$ is an ordinal sum
of singletons and three-element posets with one comparable pair.
In all other cases $\delta(P)>1/3+10^{-8}$. This answers a question
of Brightwell and proves Sah's Conjecture 5.2. The proof combines
bounds on expected ranks with an induction on the length of the
order into which we insert a small ideal. A formal proof in Lean
includes the finite calculations.

\medskip
\noindent
Consider sorting a finite set when some comparisons are already
known. If all compatible total orders are equally likely, how much
uncertainty can we guarantee in a single comparison? Let $P$ be the
partial order of known comparisons and assume it is not a chain.
Choose a linear extension $f$ uniformly at random. With $f_x$ the
rank of $x$, put
\[
  p(x,y)=\PP(f_x<f_y),\qquad
  \delta(P)=\max_{x\ne y}\min\{p(x,y),p(y,x)\}.
\]
The $1/3$--$2/3$ conjecture in sorting \cite{kislitsyn,fredman,lin} asks whether $\delta(P)\ge 1/3$.
For the three-point order $2+1$ with a single strict relation,
$\delta=1/3$. In an ordinal sum each block precedes every later
block. Concatenating copies of $2+1$, possibly interspersed with
singletons, preserves this value. Brightwell asked whether there
is a gap immediately above it \cite{brightwell,sah}.

\begin{teo}\label{general}
Let $P$ be a finite poset that is not a chain. If $P$ is an ordinal sum
of singletons and copies of $2+1$, then $\delta(P)=1/3$. Otherwise
\[
                 \boxed{\displaystyle \delta(P)>\frac13+10^{-8}.}
\]
\end{teo}

This resolves Sah's Conjecture 5.2 \cite[p.~15]{sah}. It includes both
the closed interval statement and the characterization of equality.
We leave the optimal margin for arbitrary width open.

\paragraph{Related work.}
At width two, Linial \cite{lin} proved the closed interval statement,
Aigner \cite{aig} characterized equality, and Sah \cite[Theorem 1.4]{sah}
proved a uniform gap. Ma \cite{ma} subsequently gave a 57-point
counterexample to the value proposed in \cite[Conjecture 5.1]{sah}.
This also rules out the margin suggested just after Conjecture 5.2.
At width three, \cite[Theorem 4.1]{gold} classifies equality, and
Chiang \cite{chiang} reports $\delta\ge 67/200$.

Bai and Chan \cite[Theorems 1.3 and 1.4]{bai} report the margin
$1/1\,500\,000$ for widths $3,4,5$ and widths at least $30$.
They discuss equality on page 4.
The proposed proof deposited by Steven Heilman
\cite[Theorem 1]{prueba} treats the closed interval at all widths.
Its second version includes a gap at width at least $32$ and
restrictions on the first three labels when $\delta\le 1/3+10^{-30}$
\cite[Theorems A.1.1 and B.1.1]{prueba}. The accompanying archive
\cite{archivo} includes additional stability computations for one child.

\clearpage
\paragraph{The difficulty near equality.}
Under $\delta\le1/3+\eps$ with $\eps=10^{-8}$, order the elements
by expected rank. After the initial reductions
one case has just two minimal elements $1,2$ and just one point $3$
whose only predecessor is $1$. Every extension then starts with
$2$, $12$ or $13$. Interchanging the first two letters of extensions
starting with $12$ shows that the probability of this opening is
at most that of $2$. The latter and the probability of $13$ are
inversion probabilities, each at most $\delta$, by \eqref{orfin}.
If $\delta<1/3$ this gives an immediate contradiction.
For $\delta\le 1/3+\eps$ all three probabilities must be within
$2\eps$ of $1/3$. We show that whenever an additional letter can
follow one of these openings, it does so often enough to distinguish
a missing possibility from a rare one. Section~\ref{unico} uses
this distinction to force two precise predecessor sets or an initial
$2+1$ block.

\paragraph{Method and dependence on prior work.}
General lower bounds were obtained in \cite{kahn,bft,acpp}.
In a different direction, Aires \cite{aires} proves that the balance
constant tends to $1/2$ as the width tends to infinity.

We adapt the prefix strategy of \cite{bai,prueba} and use the rank
estimates and conditional insertion method in \cite{prueba,archivo}
as a starting point. We supply the arguments needed here.
Sections~\ref{base}--\ref{demoradas} develop separation estimates,
a recurrence using one ideal to bound the deviation of a mean rank
from its label, and a common estimate for late occurrences of
predecessor sets. Section~\ref{insercion} proves positivity by
induction on a word of arbitrary length. Section~\ref{arbol} covers
the possible prefixes by three trees, using at most twelve original
labels at a time. Each excluded case yields a score of nonpositive
expectation whose sum is strictly positive conditional on each
exterior order. Section~\ref{pruebas} checks all $14\,626$
combinations including rounding errors. Appendix~\ref{af}
gives the rank-difference inequality used in the formalization.

\section{Linear extensions, ranks and waiting times}\label{base}

\subsection{Reduction to a single block}
Throughout, fix the rational numbers
\[
             \eps=10^{-8},\qquad q=\frac13+\eps.
\]
Every finite poset is an ordinal sum of the components of its
incomparability graph. Indeed, a point outside one component is
comparable with every point of the component. Transitivity forces the
direction of comparison to be constant along each edge. Applying this
observation in both components shows that the direction does not depend
on the two points chosen. Linear extensions are freely concatenated
from those of the blocks. Thus each block inherits its own uniform law.

A singleton contributes no random comparison. In $2+1$ with $1\prec3$,
the three extensions are $123,132,213$, giving $\delta=1/3$.
It suffices to show that a nonsingleton component with $\delta\le q$
must be $2+1$. Suppose otherwise. The component has at least two minimal
elements, since a unique minimal element would be comparable with every
point. It has at least four points. On two or three points every other
connected case has a pair of interchangeable incomparable points and
hence a comparison of probability $1/2$.

Adjoin a chain of a hundred elements above the component. This supplies
all ranks and markers used below. Write $P$ for the resulting order and
$N$ for its cardinality. The new comparisons are deterministic, and the
old ones retain their probabilities. Thus $\delta(P)\le q$.
The three lowest elements in order of expected rank cannot form an
initial ordinal summand, as the cut would split the original component.

For a uniform linear extension $f$, let $f_i$ be the rank of $i$, counted
from $1$ to $N$, and $h_i=\E f_i$. Put $D_i=\{j:j\pred i\}$ and
\[
  T_i=\max_{j\pred i} f_j,\qquad S_i=\min_{i\pred j}f_j,\qquad
  w_i=h_i-\E T_i,\qquad a_i=\frac{e(P\setminus\{i\})}{e(P)}.
\]
Use $0$ and $N+1$ for the two empty extrema. Here $e$ counts linear
extensions. An ideal contains all predecessors of each of its points.

\subsection{Two laws on deleting a letter}
After deleting $i$ from $f$, condition on the remaining word.
There are $J$ consecutive legal slots, and reinsertion is uniform
among them. The induced law on remaining words is the uniform law of
the reduced poset biased by $J$. Counting each word once at its first
or its last slot gives
\begin{align}
  \PP(f_i=T_i+1)=\PP(f_i=S_i-1)&=a_i=\E(1/J),\label{ai}\\
  w_i=\E(S_i-f_i)&=\frac{1+\E J}{2}\ \ge\ \frac{1+1/a_i}{2}.
  \label{wi}
\end{align}
In particular $w_i\ge1$. A fixed nonzero value of $f_j-f_i$ occurs in
at most one slot, so its probability is at most $\min(a_i,a_j)$.
If $i\pred j$, then $h_j-h_i\ge\max(w_i,w_j)$.

\subsection{Deletion and the ideal before a letter}

We need two comparisons of induced orders. Write $\pi_H(v)$ for the
probability that $v$ is last in $H$, taken as zero unless $v$ is a
maximal element of $H$.

\begin{lema}\label{borrado}
Deleting a maximal element can only increase, in the weak sense, the
probability that another maximal element is last. Dually, deleting
an ideal cannot decrease the probability that a surviving minimal
element comes first. If $A$ is a set of surviving points, the expected
rank of the first point of $A$ cannot increase on deletion of an ideal.
For $A=\varnothing$ use the size of the order plus one.
\end{lema}
\begin{proof}
Prove the first assertion by induction on the size of an order with
distinct maximal elements $a,b$. Let $J$ be the order without them
and $K=J\cup\{b\}$. For an ideal $H\subseteq K$ containing all the
predecessors of $a$, set $g(H)=e(H\cup\{a\})/e(H)$, with
$e(\varnothing)=1$. Set $g(H)=0$ if a predecessor is missing.
We need $g(K)\ge g(J)$. The case of empty $J$ is immediate. For
$H=J,K$, counting by the last point gives
\[
           g(H)=1+\sum_{v\text{ maximal in }H}\pi_H(v)g(H\setminus\{v\}).
\]
For each maximal $v$ of $J$ write $g_v=g(J\setminus\{v\})$.
By induction $\pi_K(v)\le\pi_J(v)$ and $g_v\le g(J)$. In the second
comparison the left side vanishes if $v\prec a$. If $v$ is still
maximal in $K$, then $g(K\setminus\{v\})\ge g_v$, again by induction.
The contribution from $b$ covers the losses, since
\[
 g(K)-g(J)\ \ge\ \pi_K(b)g(J)-
        \sum_{v\text{ maximal in }J}(\pi_J(v)-\pi_K(v))g_v\ \ge\ 0 .
\]
In the last sum the coefficients are nonnegative and total $\pi_K(b)$.
Duality and successive deletion of minimal elements prove the second assertion.

For the third assertion it suffices to delete one minimal element
$b\notin A$. The empty set is immediate. Let $J=K\setminus\{b\}$.
Now take $g(H)$ to be the expected rank of the first element of $A$
in $H$ when $A\subseteq H$ and zero otherwise. For $H=K,J$ the same
recurrence holds, reading by the \emph{first} point and using first
probabilities. The comparison of these probabilities has just been
proved. For $v\in A$ use $g_v=0$, and for $v\notin A$ apply induction
to the smaller orders. The displayed calculation then gives the claim.
\end{proof}

After a fixed prefix the remaining order carries its uniform law.
For a minimal $i$ the conditional probability of picking it next is
therefore at least $a_i$ until it appears. In particular
\begin{equation}\label{riesgo}
 h_i\le1/a_i\quad(i\text{ minimal}),\qquad
 \PP(i\text{ next}\mid\text{prefix})\ge(2h_i-1)^{-1}
 \quad(i\text{ available}).
\end{equation}
The first estimate sums a geometric tail. For the second, $i$ is
minimal in the remainder. Apply \eqref{wi} there and use
Lemma~\ref{borrado} with $A=\{i\}$. We may also stop at any time
determined by the prefix. The conditional expected remaining rank of
$i$, if still absent, is at most $h_i$.

\begin{lema}\label{pivote}
Fix a letter $x$. Condition the set $I$ of letters preceding it in the
extension to contain one fixed set and avoid another. Whenever this
event is possible, any two increasing functions of $I$ have nonnegative
covariance under the conditional law.
\end{lema}
\begin{proof}
For two ideals $H,J$ one has
\[
                 e(H\cup J)e(H\cap J)\ge e(H)e(J).
\]
To see this, add one point at a time to $H\cap J$ to reach $H$ through
ideals. Add the same points starting at $J$ to reach $H\cup J$.
Each multiplicative factor is the reciprocal of the probability that
the new point is last. The point is maximal on the second path as
well, since $J$ is an ideal omitting it. By Lemma~\ref{borrado} the
second factor is at least the first. Duality gives the same inequality
for filters.

The admissible $I$ are the ideals containing all predecessors of $x$
and omitting $x$, subject to the given restrictions. They form a
distributive lattice under intersection and union. Let $R$ be the
complement of $I\cup\{x\}$, a filter. The weight of $I$ is proportional
to $e(I)e(R)$. Given these two parts, their extensions are independent
and uniform. The preceding inequalities for ideals and filters make
the weight log-supermodular. The finite FKG inequality \cite{fkg}
gives the conclusion.
\end{proof}

\subsection{Differences of ranks}\label{orientacion}

By the Kahn--Saks theorem \cite[Theorem 2.5]{kahn}, also stated in
\cite[Theorem 1.2]{ks}, the probabilities of a rank difference on
the positive integers form a log-concave sequence. One may impose
the corresponding comparison, since rescaling does not affect the
inequality. There are no internal zeros. Indeed, extensions respecting
that comparison are connected by adjacent swaps of incomparable
points, by bringing the letters in turn to their desired positions.
Each swap changes the difference by at most one.

A nonnegative log-concave sequence with interval support has log-concave
tails. Starting at the first positive term, the ratio of successive tails
is a weighted average of successive mass ratios, with the denominators
as weights. Trimming from the left cannot increase the average. Before
the support the tail ratio is one.

Consider incomparable points $x,y$ oriented so that
$p=\PP(f_y<f_x)\le q$. Put $D=f_y-f_x$, $d=\E D$,
$a_j=\PP(D=j)$ and $b_j=\PP(D=-j)$ for $j\ge1$. Here $a_j$ denotes
a mass of the difference locally. The adjacent swap gives $a_1=b_1=a>0$.
For positivity, place all predecessors of the two points first and
then the two points. Put $\ell=p/a\ge1$ and $r=1+1/\ell$.

\section{Separation and displacement}\label{rangos}
We draw on the rank note in \cite{archivo} and on \cite[Section 3]{prueba}.
Here we give a finite-difference proof of the insertion estimates, three
bounds for triples and a recurrence using one ideal. We will prove
\begin{align}
 h_j-h_i&\ge\max\{2/3-6\eps,\ .387+.0735(w_i+w_j),\
                         .453+.0938\max(w_i,w_j)\},\quad i<j,
 \label{separacion}\\
 D_*&=\max_i|h_i-i|\le1.688. \label{desplazamiento}
\end{align}
Unless explicitly indicated, decimals in inequalities are exact
rationals. We use $\eps$ for the global margin and $\varepsilon$ for a
local conditional probability.

\subsection{Bounds for a comparison}
\paragraph{The second coefficient.}
We claim $a_2+b_2\le2a$. In an extension with the two points at distance
two, the middle letter can be moved to the immediate left or right of
the pair in at least one of the two directions. Otherwise the two
points would be comparable. If both moves are possible, assign half
weight to each image. If just one is possible, assign full weight.
In the images forget the internal order of the adjacent pair. There
are $a\,e(P)$ possible images. For the left neighbour of an image at
most two preimages use that letter in the middle. If both occur,
the neighbour is incomparable with both points, so each preimage
contributes half weight. If at most one occurs, the weight is again
at most one. Repeating for the right neighbour proves the claim.

The tails $s_j=\sum_{i\ge j} b_i$ have $s_1=p$ and $s_2=p-a$.
Their ratios are nonincreasing. From $s_3\le s_2^2/p$ we get
$b_2\ge a-a^2/p$, hence $a_2\le ar$. Log-concavity of the positive
masses and geometric summation give
\[
 a_j\le ar^{j-1},\qquad \PP(D\le k)\le pr^k \quad(k\ge0),\qquad
 \E\pos{-D}=\sum_{j\ge1}s_j\le p^2/a .
\]
Adding the bounds for $\PP(D\le i)$ for $0\le i<k$ to the last bound,
\[
              \E\pos{k-D}\le p\ell r^k,\qquad d\ge k-p\ell r^k .
\]

\paragraph{Orientation.}
For $t\ge0$ average the bound for $d$ over the two integers bracketing
$\ell t$, with mean $\ell t$. If $\ell t=k+u$ with $k$ integral and
$0\le u<1$, the average of the power is $r^k(1+u/\ell)\le e^t$.
Taking $t=\log(1/p)$ gives
\begin{equation}\label{orfin}
                    d\ge \ell(\log(1/p)-1)>0 .
\end{equation}
The comparable case is immediate. Under $\delta(P)\le q<1/e$
the means are therefore distinct. Label the points in increasing order
of their means. From now on $x<y$ refers to the labels and $x\prec y$
to the partial order. We have
\[
 q_{ij}=\PP(f_j<f_i)\le q\quad(i<j),\qquad
 D_j\subseteq[j-1],\qquad d_j=\sum_{i\in D_j}2^{i-1}.
\]
In particular $[j]$ is an ideal, and each code includes all transitive
predecessors. A label refers to this fixed order, a rank to the random
extension.

It follows, since $p\le q$, that $d\ge L_k(\ell)$, where
\[
 L_k(\ell)=k-q\ell r^k\ (k\ge1),\qquad
 L_0(\ell)=5/2-q(\ell+5/2+2/\ell).
\]
For index zero use $a_2\le a_1+a_3$. Indeed, starting from adjacent
$xy$, try moving $x$ one place earlier or $y$ one place later. Every
word at positive distance two is obtained at least once, since its
middle letter is incomparable with at least one endpoint. If both moves
are legal from the same word, doing both produces a word at distance
three from which the original word can be reconstructed. Hence
$a_2\le(1-p)/2$ and
$\E D_+\ge 2(1-p)-a_1+\PP(D\ge3)\ge(5/2)(1-p)-2a_1$.
Subtract the bound $p\ell$ for $\E\pos{-D}$.

We will use two consequences,
\begin{equation}\label{par}
 d\ge 2/3-6\eps,\qquad d\ge .49+.0986\ell .
\end{equation}
For the latter, $L_{k+1}-L_k=1-qr^k$ for $k\ge1$ shows that the upper
envelope over $k\ge1$ consists of concave arcs with endpoints at $1$
and $\ell_k=(q^{-1/k}-1)^{-1}$ for $k\ge2$. Its value at $\ell_k$
is $k-\ell_k$. For real $k$, with $v=(\log(1/q))/k$,
\[
 \frac{\dd\ell_k}{\dd k}=\frac1{\log(1/q)}
       \left(\frac{v}{2\sinh(v/2)}\right)^2\le\frac1{\log(1/q)}<1/1.0986.
\]
At $k=2$ we have $2-1.0986\ell_2>.49$. At the other endpoint $\ell=1$
use $L_2$. Concavity now gives the line. For the first bound of
\eqref{par} the line suffices for $\ell\ge2$, and on $[1,2]$ use
concavity of $L_0$, whose value at both endpoints is
$2/3-(11/2)\eps$. For comparable points the difference is at least one.

\subsection{Incorporating the waits}
Put $W=w_x+w_y$, $w=\max(w_x,w_y)$,
$1/2\le\theta<1$, $s=1-\theta$,
$0<c\le s(1-\frac23\sqrt{2s})\le1/6$ and
$h=j+u\ge2$ with $j$ integral, $0\le u<1$. Define
\begin{align*}
 G&=(\ell+u)r^j+\frac{r^{j-1}}{6\ell}\big((1-u)^3+ru^3\big),\\
 H&=G-c(r^j-1-j/\ell),\\
 G_1&=(\ell+u)r^j+\frac{r^{j-1}}{2\ell}
               \left((1/2-u)_+^2+r(u-1/2)_+^2\right).
\end{align*}
We will use the two bounds
\begin{align}
 d&\ge \frac c\theta W+
 h-\frac{qH-sq(2+(h-1)/\ell)+c(2+2q-q/\ell)}{\theta},
 \label{insdos}\\
 d&\ge s w+h-s/2-q(G_1-s)/\theta .\label{insuna}
\end{align}

\paragraph{Two letters.}
Delete $x,y$ and condition on the remaining word with its induced law.
Let $m\le L$ be the lengths of their slot intervals and $o$ the size of
the overlap. There are $mL+o$ equiprobable placements. Put
$K=(m+L)/2$ and $\varepsilon=o/(mL+o)$. Let $V$ be the slot of $y$
minus that of $x$ when the slots are chosen independently. The following
procedure samples $D$. With probability $1-\varepsilon$ use
$V+\operatorname{sgn}V$, breaking a tie with a fair sign. With the
remaining probability choose a uniform common slot and a fair order.
Thus $\E\varepsilon=a$ and
$\E[(1-\varepsilon)\PP_0(V=k-1)]=a_k$ for $k\ge1$, where subscript
zero denotes conditional probability.

By \eqref{wi}, $W=\E[(K+1)(1+\varepsilon)]$. Indeed the distance
between the boundaries of an interval of $m$ slots is $m+1$ plus one
if the other letter falls inside, which happens with probability
$o(m+1)/(mL+o)$. The other interval contributes the analogous formula.
The $o^2$ pairs from the overlap have mean sign zero. Hence
\[
 2(1-(K+1)\varepsilon)-\E_0\operatorname{sgn}D
 \ \ge\ \frac{(m-o)(L-o)}{mL+o}
 \ \ge\ \sum_{k=2}^j(\PP_0(D=k)-\varepsilon).
\]
For the last inequality, count slot pairs of difference $t$.
Their counts rise by ones to $m$, stay there for $L-m+1$ terms,
then decrease by ones. The total positive excess above $o$ is
$(m-o)(L-o)$. Averaging gives
\begin{equation}\label{signos}
 \E[(1-\varepsilon)K]\ge W-2+a-2p+\sum_{k=2}^j(a_k-a).
\end{equation}

\paragraph{Two finite-difference sums.}
For $\Phi(t)=t_+-st$ we have the identities
\begin{align}
 \Phi(t)+\tfrac12\pos{1/2-|t|}^2
    &=\tfrac12\left(\pos{t+1/2}^2-\pos{t-1/2}^2\right)-st,\notag\\
 \Phi(t)+\tfrac16\pos{1-|t|}^3
    &=\tfrac16\left(\pos{t+1}^3-2t_+^3+\pos{t-1}^3\right)-st .
    \label{corrige}
\end{align}
Expand on each interval to check them. Consider a uniform variable on
$k$ consecutive integers centred at its mean, or the difference of two
independent centred uniforms of lengths $m,L$. In either case call
the centred variable $Z$. We need a lower bound on the expectation at
$Z-t$ of the first line in the first case, and the second in the
second case. It suffices to take $t\ge0$. By symmetry the expectation
at $Z+t$ then exceeds the one at $Z-t$ by $(1-2s)t$.

In the first case summation cancels the interior terms, leaving
\[
            st+\frac{\pos{k/2-t}^2}{2k}\ge \theta sk/2 .
\]
The minimum occurs at $t=k(1/2-s)$. In the second case set $v=(L-m)/2$.
Summing the second difference over the rectangle of slots, first in
one direction and then the other, leaves just the four corners.
Two vanish for $t\ge0$. We obtain
\[
 st+\frac{\pos{K-t}^3-\pos{v-t}^3}{6mL}
   \ \ge\ st+\frac{\pos{K-t}^3}{6K^2}
   \ \ge\ cK .
\]
Indeed $mL=K^2-v^2$ and $\pos{v-t}\le(v/K)\pos{K-t}$.
For the second inequality minimize at $t=K(1-\sqrt{2s})$ and use
the choice of $c$.

\paragraph{Application to two letters.}
With $z=h-1$ apply the second line of \eqref{corrige} to $V-z$.
The cubic correction occurs only for $V=j-1,j$. After weighting by
$1-\varepsilon$ and averaging it contributes
$\big((1-u)^3a_j+u^3a_{j+1}\big)/6$.

In the first part of the sampling procedure, going from $\Phi(V-z)$
to $\Phi(D-h)$ adds $2s$ for the negative sign and zero for the
positive sign. The second part contributes $s(h-1)$ plus $2s$ for
the negative sign. Consequently
\begin{align*}
 \theta(d-h)+\E\pos{h-D}
 &\ge c\,\E[(1-\varepsilon)K]-
 \frac{(1-u)^3a_j+u^3a_{j+1}}6+s\big(2p+a(h-1)\big).
\end{align*}
Use \eqref{signos} and
$\E\pos{h-D}\le p\ell+ph+\sum_{k=1}^j(h-k)a_k$.
Solving for an upper bound on $cW$, the coefficients of $a_k$ for
$2\le k<j$ are $h-k-c>0$. At $k=j\ge2$ use
$u+(1-u)^3/6\ge1/6\ge c$. At $k=j+1$ the coefficient is $u^3/6$.
Thus we may replace each $a_k$ by $ar^{k-1}$. The geometric sum yields
\eqref{insdos} with $p$ in place of $q$. Replacing $p$ by $q$ is valid
since $H\ge(\ell-c)r^j+c\ge\ell+5j/6$ and
$s(2+(h-1)/\ell)\le1+j/2$.

\paragraph{One letter.}
On deleting the point of larger wait, $V=D-\ind_{\{D>0\}}$ is
conditionally uniform on $k$ consecutive integers, with $\E k=2w-1$.
We have $\Phi(D-h)=\Phi(V-(h-1))+s\ind_{\{D<0\}}$.
Apply the first difference in \eqref{corrige}. The correction is
$(1/2-u)_+^2/2$ for $V=j-1$, $(u-1/2)_+^2/2$ for $V=j$, and zero
elsewhere. Substituting the same geometric bounds gives
$\theta s(w-1/2)\le pG_1+\theta(d-h)-sp$.
This gives \eqref{insuna}. Keeping the exact correction permits the
calculation of \eqref{desplazamiento} without a preliminary bound on
longer stretches of letters.

\subsection{Certifying the separation bounds}\label{tabla}
Write \eqref{insdos} and \eqref{insuna} as $d\ge I+\kappa z$,
with $(z,\kappa,\eta)=(W,c/\theta,.0735)$ and
$(w,s,.0938)$, respectively. The intercepts $I$ are concave in $\ell$
for the finite choices used below. For one wait, expand $G_1$ as a
linear term in $\ell$ and a polynomial in $1/\ell$ with nonnegative
coefficients. For two waits the coefficients of $\ell^{-i}$ in
$H-s(h-1)/\ell-c/\ell$, for $i=1,\ldots,j+1$, are
\[
 \binom j{i+1}+u\binom ji+
 \frac{(1-u)^3\binom{j-1}{i-1}+u^3\binom j{i-1}}6
 -\begin{cases}s(h-1)+c&i=1,\\ c\binom ji&i\ge2.\end{cases}
\]
Their nonnegativity is checked for each finite parameter choice.

\paragraph{The tail.}
For $\ell\ge40$ take $h=\ell+1$, $\theta=.9062$ and
$c=.0735\theta$. We have $H,G_1\le G$. For the second comparison use
$3(1/2-u)_+^2\le(1-u)^3$ and its reflection.
With $v=1/\ell$,
\[
 \log(G/\ell)\le1+v/2+7v^2/24 .
\]
Indeed $(1+v)\log(1+v)/v\le 1+v/2$ by differentiating after multiplying
by $v$. The term $\log(1+uv)-u\log(1+v)$ is at most $v^2/8$, as its
derivative is bounded by $v/4$. The logarithm of the correction factor
is bounded by $v^2((1-u)^3+ru^3)/(6r(1+uv))\le v^2/6$.
For $0\le v\le1/40$ we have $\exp((1/2+7/960)v)\le1+.511v$ by
convexity and the value at the right endpoint.

Since $j\ge\ell\ge40$, the binomial formula gives
$r^j-1-j/\ell\ge j(j-1)/(2\ell^2)\ge39/80$. Using $qe<\theta$
we obtain
\begin{align*}
 I_{\rm two}&\ge1-.511+3sq/\theta-.0735(2+2q-39q/80)>.407,\\
 I_{\rm one}&\ge1-.511+sq/\theta-s/2>.472 .
\end{align*}

\paragraph{Five choices of $\theta$ on bounded intervals.}
We verify $d\ge B+\eta z$ whenever $z\ge z_0$ for the pairs $(z_0,B)$
in the following table.
\begin{center}
\begin{tabular}{ccl}
\toprule
$z$&$\eta$&$(z_0,B)$\\
\midrule
$W$&$.0735$&$(0,.387),(6,.390),(7,.397),(8,.403),(10,.407)$\\
$w$&$.0938$&$(0,.453),(4,.463),(5,.468),(6,.472)$\\
\bottomrule
\end{tabular}
\end{center}
The tail is settled. Partition $[1,8]$ into intervals of length $1/20$
and $[8,40]$ into intervals of length $1/4$.
Let $m$ and $\mathcal E$ be the midpoint and endpoint set of such an
interval. Take
\[
  \theta\in\{.70,.80,.85,.875,.9062\},\quad
  a=\min(1,5\theta/4-1/8),\quad
  h_0=\max\{2,\,[a(m+1/2)+1/2]_{1/20}\}.
\]
Try $h=h_0$ and $h=[h_0]_1$, where $[z]_p$ is the nearest multiple
of $p$, ties going to the even index. For both use
\[
   c=s\left(1-\frac{2(1+\lfloor\sqrt{\lfloor2s10^{18}\rfloor}\rfloor)}
                    {3\cdot10^9}\right).
\]
The constraints on $c$, concavity and $\kappa\ge\eta$ are checked by
rational arithmetic. For each choice compute
\[
  L=\max_{0\le k\le50}\min_{\ell\in\mathcal E}L_k(\ell),\qquad
  I_*=\min_{\ell\in\mathcal E} I(\ell).
\]
Concavity gives $d\ge L$ and $d\ge I_*+\kappa z$ throughout the interval.
For each table entry and each interval some choice satisfies
\[
 \max\left\{(1-\eta/\kappa)L+(\eta/\kappa)I_*,
                    I_*+(\kappa-\eta)z_0\right\}>B.
\]
The first term uses a convex combination and the second uses $z\ge z_0$.
The $5198$ choices are generated in \code{separacion.py}. The smallest
margin among the best bounds exceeds $.000119$.

For comparable points $d\ge w$ suffices for all the lines since $W\le2w$
and $w\ge1$. This proves \eqref{separacion}. In the recurrence write
$g(w_x,w_y)$ for the maximum of $.666666$ and the applicable table lines,
rounded down to millionths. This lower bound is nondecreasing in both
waits.

\subsection{Separation along the label order}\label{caminos}

For any integer $k\ge0$ with $i+k\le N$ we will show
\begin{equation}\label{salto}
 h_{i+k}-h_i\ \ge\ \psi(k)=\max\{2k/3,\ 3k/4-1/6\}-8k\eps.
\end{equation}
The first term follows from \eqref{separacion}. For the second we add
two-step bounds. The argument for triples reduces to three rows of
integers.

\paragraph{Two letters.}
For $x<y$ write $d=h_y-h_x$ and $p=\PP(f_y<f_x)$. Define the
\emph{contact} $a_{xy}$ as the probability that $y$ comes immediately
after $x$ if the two are incomparable. For comparable pairs put $a_{xy}=0$.
By interchange the reverse contact is the same. We claim
\begin{equation}\label{contacto}
 d+2a_{xy}\ge1-5\eps,\qquad d\ge 7/3-5p-\eps\quad(x\parallel y).
\end{equation}
The first also holds for comparable pairs. In the incomparable case
recall $\ell=p/a_{xy}$ and $L_j$ from Section~\ref{rangos}.
Before replacing $p$ by $q$, the coefficient of $-p$ at index zero was
$\ell+5/2+2/\ell>5$. For $\ell\ge2$ an index $j\ge3$ is available
on the envelope in the proof of \eqref{par} since $q(1+1/\ell)^2<1$.
The coefficient there is $\ell(1+1/\ell)^j\ge27/4$. Thus in both cases
we may add $5(q-p)$ to the first bound of \eqref{par}, giving the second
inequality of \eqref{contacto}. After adding $2a_{xy}=2p/\ell$ one
can still replace $p$ by $q$. For $\ell\le2$, $L_0$ gives
$5/3-\ell/3-(\ell+5/2)\eps\ge1-5\eps$. For $\ell\ge2$ use
$.49+.0986\ell+2/(3\ell)>1$.

\paragraph{Incomparable endpoints.}
For $a<b<c$ with $a\parallel c$ we will prove
\begin{equation}\label{terna}
              g=h_c-h_a\ge3/2-15\eps .
\end{equation}
If either consecutive pair is comparable, $1+2/3-6\eps$ suffices.
Suppose the three letters form an antichain. Write $\ell_1,\ell_2$
for the parameters of $ab$ and $bc$. By duality assume
$\ell_1\le\ell_2$. If $\ell_2\ge7/2$ use \eqref{par}, since
$.49+.0986\cdot7/2>5/6+6\eps$. We are also done for $\ell_1\ge7/4$
and $\ell_2\ge12/5$. Indeed $d>.73$ for $\ell\ge7/4$ and $d>.77$
for $\ell\ge12/5$. Evaluate $L_3$ on $[7/4,9/4]$, $L_4$ on
$[9/4,12/5]$ and $L_4$ on $[12/5,3]$ at the endpoints and use
concavity. From three onwards apply \eqref{par}.

The three rectangles in the table cover what remains. Write
$A=[1,7/4]$, $B=[1,9/4]$, $C=[9/4,7/2]$, $E=[7/4,12/5]$.
\begin{center}
\begin{tabular}{cccrr}
\toprule
$\ell_1$&$\ell_2$&$m$&$v$&$w$\\
\midrule
$A$&$B$&4&$(-1,-4,0,4,4)$&$(1,-4,0,4,2)$\\
$A$&$C$&16&$(2,-10,6,22,4)$&$(16,-17,1,2,2)$\\
$E$&$E$&5&$(4,-5,0,4,1)$&$(4,-5,0,4,1)$\\
\bottomrule
\end{tabular}
\end{center}
Each vector assigns values to differences $1,2,3,\ge4,<0$, in this
order. For either pair let $D$ be its difference, $v$ its vector and
$(u_1,u_2,u_3,u_4,u_-)=3/4+v/m$ componentwise. Put $s=4-u_4$.
We show $\E D\ge\E u(D)-3s\eps$. Check $s\ge0$, $u_2+s\ge2$,
$u_3+s\ge3$ and, at both endpoints $x$ of the interval,
\[
 u_1+s-1+(u_2+s-2)(1+1/x)+(u_3+s-3)(1+1/x)^2
                  +(u_- -2s)x+x^2\le0 .
\]
By convexity this holds at $x=\ell$. Indeed, to bound
$\E u(D)-\E D$, add $s$ to all five costs and subtract it at the end.
Bound the masses at $2,3$ by $a_{xy}(1+1/\ell),a_{xy}(1+1/\ell)^2$
and the expectation of $(-D)_+$ by $p\ell$. The increased cost for
$D\ge4$ is four, at most $D$. This bounds the difference by $a_{xy}$
times the displayed left side plus $s(3p-1)$. The first term is
nonpositive and the second is at most $3s\eps$.

\paragraph{Checking the three sums.}
Fix the word outside $a,b,c$. The legal slot intervals $[l_i,r_i]$
cannot have $r_i+1=l_j$, as this would give an exterior letter forcing
$i\prec j$. Split an interval at the cut $t,t+1$ if no right endpoint
is $t$ and no left endpoint is $t+1$. The partition preserves the
restriction and assigns every word exactly once. Iterate until every
crossed cut is blocked.

In a connected component of overlapping intervals on $h$ letters,
each internal cut is crossed and needs a distinct blocking endpoint.
The two outermost endpoints cannot block an internal cut. Thus the
span is at most $2h-2$. Between components it suffices to retain a slot
difference of three if the original was larger, as rank distances are
already at least four. With $r$ components the total span is at most
$6-2r+3(r-1)=3+r\le6$. Translate the start to zero.

Each choice of slots and each admissible order of ties gives one word.
Here is the complete calculation using \code{product} and
\code{permutations} from \code{itertools}. The list \code{rows} holds
the three pairs of vectors $(v,w)$ in table order.
\par\noindent\begin{minipage}{\linewidth}\small
\begin{verbatim}
def col(d):
    return 4 if d < 0 else min(4,d)-1
I = [(l,r) for l in range(7) for r in range(l,7)]
for T in product(I,repeat=3):
    if any(r+1 == l for _,r in T for l,_ in T): continue
    S = [0,0,0]
    for t in product(*(range(l,r+1) for l,r in T)):
        for i,j,k in permutations(range(3)):
            if not t[i] <= t[j] <= t[k]: continue
            f = [0,0,0]
            f[i],f[j],f[k] = t[i],t[j]+1,t[k]+2
            x,y = col(f[1]-f[0]),col(f[2]-f[1])
            for a,(v,w) in enumerate(rows):
                S[a] += v[x]+w[y]
    assert min(S) >= 0
\end{verbatim}
\end{minipage}\par
There are $14\,140$ profiles and $752\,532$ words. The three rows
have $8$, $11$ and $23$ profiles of sum zero, respectively. Averaging,
$\E v(f_b-f_a)+\E w(f_c-f_b)\ge0$. Each pairwise bound applies
to the unconditional law. Since $3(s_1+s_2)\le15$ in each row,
we obtain \eqref{terna}.

\paragraph{Comparable endpoints.}
For $2\le j\le N$ set $c_j=a_{j-1,j}$, so
$c_j=\PP(f_{j-1}=f_j+1)\le q$. Put $c_1=c_{N+1}=0$.
Let $a=i,b=i+1,c=i+2$. If $a\prec c$ then
\begin{align}
 g&\ge4/3-2\eps+c_i+c_{i+3},\notag\\
 g&\ge2-6\eps-c_{i+1}-c_{i+2}.\label{comp}
\end{align}
For the first line, $b$ lies between the endpoints with probability
$1-q_{ab}-q_{bc}\ge1/3-2\eps$. If $i-1$ occurs just after $a$ or
$i+3$ just before $c$, each such letter also lies inside. For the
second line use the pointwise inequality
\[
 f_c-f_a\ge1+3\ind_{\{f_a<f_b<f_c\}}
    -\ind_{\{f_b=f_a+1\}}-\ind_{\{f_c=f_b+1\}} .
\]
Indeed every consecutive pair $j-1,j$ satisfies
$3q_{j-1,j}+\PP(f_j=f_{j-1}+1)\le1+3\eps+c_j$.
For comparable points an inversion is impossible, and for incomparable
points use interchange.

\paragraph{Cancelling the boundary terms.}
Put $F_j=(1/12-c_j)_+$. By \eqref{par} and \eqref{contacto},
$h_{i+1}-h_i\ge2/3+F_{i+1}-6\eps$. For every two-step segment,
\begin{equation}\label{potencial}
 h_{i+2}-h_i\ge3/2+F_{i+1}+F_{i+2}-F_i-F_{i+3}-15\eps .
\end{equation}
For incomparable endpoints use \eqref{terna}. Also for $j=i+1,i+2$
the same one-step bounds give $g\ge5/3-2c_j-11\eps$. Together these
three bounds give at least $3/2+2\max(F_{i+1},F_{i+2})-15\eps$.
For comparable endpoints with both inner contacts at least $1/12$,
use the first line of \eqref{comp} with $c_j\ge1/12-F_j$. If one
is smaller, say $c_j<1/12$, the second line and the bound $q$ on
the other give $g\ge5/3-c_j-7\eps$, sufficient since the other $F$
is at most $1/12$.

Finally induction on $k$ gives
\[
 h_{i+k}-h_i\ge 3k/4+F_{i+1}-F_i-1/12-8k\eps .
\]
For $k=0,1$ use $0\le F_j\le1/12$ and the one-step bound. For $k\ge2$
add \eqref{potencial} and the induction bound starting at $i+2$. Terms
indexed by $i+2,i+3$ cancel. Applying $0\le F_j\le1/12$ again proves
\eqref{salto}.

\subsection{An identity for ideals}\label{ideales}
We use Haqi's weighted ideals \cite{haqi} in the localized form of
the rank note \cite{archivo}. For a nonempty ideal $I$ of size $m$
let $\lambda_a$ be the probability that a uniform extension of $I$
ends in $a$. Write $p_J(a)$ for this probability in another ideal,
zero if $a$ is absent or not maximal. Let $J_k$ consist of the first
$k$ points of $f$. Define
\[
 \Gamma_a=\sum_{k=1}^N \E\min(\lambda_a,p_{J_k}(a)).
\]
For points outside $I$ set $\lambda_a=\Gamma_a=0$. We have
\begin{equation}\label{ponderacion}
 m+1-\sum_{a\in I}\lambda_a h_a\le\sum_{a\in I}\Gamma_a,\qquad
 \Gamma_a\le\min(1,\lambda_a w_a).
\end{equation}

Indeed, put $H=I\cap J$. On $H$, both $\lambda_a$ and $p_J(a)$
are at most $p_H(a)$ by successive deletion of maximal elements
and Lemma~\ref{borrado}. Therefore
\[
 \sum_a\min(\lambda_a,p_J(a))
 \ \ge\ \sum_{a\in H}\lambda_a+\sum_{a\in H}p_J(a)-1.
\]
This holds also for empty $H$. For $J=J_k$ the prefix is conditionally
uniform on $J_k$. Summing expectations over $k$, the first sum on
the right contributes $\sum_a\lambda_a(N+1-h_a)$ and the second
contributes $m$, since it counts last letters belonging to $I$.
This proves the first inequality. The sum of the expectations of
$p_{J_k}(a)$ is one. The number of $k$ for which $a$ is maximal in
$J_k$ is $S_a-f_a$, of mean $w_a$. This proves the second inequality.

\paragraph{Using an incomparable neighbour.}
For $a\parallel b$ and $a<b$ recall $D=f_b-f_a$, $d,p,r,\ell$.
For any integer $j\ge0$,
\[
 \PP(D>j)=\sum_{k=1}^N\E[\ind_{\{f_b>k+j\}} p_{J_k}(a)].
\]
Conditionally on $J_k$, if $b$ is outside the prefix then the indicator
depends on the independent suffix. If $b$ belongs to the prefix it is
zero. Replacing $p_{J_k}(a)$ by $\lambda_a\ind_{\{a\in J_k\}}$ gives
$\lambda_a\E(D-j)_+$ and decreases the sum by at most $1-\Gamma_a$.
Using the bounds on $\PP(D\le j)$ and $\E(j-D)_+$ yields
\begin{equation}\label{offset}
 \Gamma_a\le pr^j+\lambda_a(d-j+p\ell r^j).
\end{equation}
Only three estimates independent of $\ell$ will be needed.

\begin{lema}\label{tres}
If $a\parallel b$, $a<b$ and $d=h_b-h_a$, then
\begin{equation}\label{lineas}
 \Gamma_a-\lambda_a d\le b'+\lambda_a(s w_a-h),\qquad
 (b',s,h)\in\{(.620,0,.236),(.251,.497,.289),(.077,.772,.378)\}.
\end{equation}
\end{lema}
\begin{proof}
Write $k$ for the index $j$ in \eqref{offset}. Randomize $k$ between
the two integers bracketing $\alpha\ell+\beta$ so as to have that mean.
Take
\[
 (\alpha,\beta,c)=(.62,.236,.62),\quad(.4,.091,.4973),\quad (0,0,q).
\]
In each case $p\E r^k\le q\E r^k\le c$. The last case takes $k=0$.
In the first two, if the lower integer is zero use
$q(1+\alpha+\beta)\le c$. If it is one and $\alpha=.62$, expanding
$\E r^k$ gives $1+\alpha+(\alpha+\beta)/\ell-(1-\beta)/\ell^2$,
at most $1+\alpha+(\alpha+\beta)^2/(4(1-\beta))\le c/q$.

Otherwise let $v=\log(1+1/\ell)$. A random variable on two consecutive
integers has variance at most $1/4$ under any weights. Applying this
to the second derivative of $\log\E e^{vk}$ with the original law
fixed and integrating gives
\[
 \log\E r^k\le v(\alpha\ell+\beta)+v^2/8
 \le \alpha+(\beta-\alpha/2)v+(\alpha/12+1/8)v^2\le\alpha.
\]
The second bound uses $v/(e^v-1)\le1-v/2+v^2/12$, obtained by series
after multiplying by $e^v-1$. For the third check the endpoints
$0$ and $\log(1+\alpha/(k_0-\beta))$ with $k_0=2,1$ respectively.
In both cases $e^\alpha\le c/q$.

Averaging gives $\Gamma_a-\lambda_a d\le c+\lambda_a((c-\alpha)\ell-\beta)$.
Set $z=(c-\alpha)/.0986$. Use $.0986\ell\le d-.49$, add $z$ times
$\Gamma_a\le\lambda_a w_a$ and divide by $1+z$. Rounding the first
two components of $(c,z,\beta+.49z)/(1+z)$ upwards and the third
downwards gives \eqref{lineas}.

The file \code{uno.py} verifies the numerical inequalities. For $e^x$
it uses the degree twenty polynomial and bounds the tail by the first
omitted term divided by $1-x/22$. For $\log x$ it uses the series of
$2\operatorname{artanh}((x-1)/(x+1))$ up to exponent 21 and a geometric
bound on the tail.
\end{proof}

\subsection{Displacement from one ideal}\label{unideal}
Pass to the dual if necessary so that $D_*=m-h_m$. This reverses
the labels and preserves waits by \eqref{wi}. Let $I=[m]$ and, for
$0\le j<m$, put
\[
          t_j=h_m-h_{m-j},\qquad u_j=w_{m-j}.
\]
In particular $t_0=0$, $j-2D_*\le t_j\le j$ and $u_j\ge1$.
For $a=m-j$ write $\lambda_j,\Gamma_j$ for the quantities in
\eqref{ponderacion} referring to $I$. By that inequality and
$\sum_j\lambda_j=1$, for $\tau\ge0$ we have
\begin{equation}\label{cortes}
 D_*+1\le\tau+\sum_{j=0}^{m-1} F_j,\qquad
 F_j=\Gamma_j-\lambda_j(t_j+\tau),\qquad
 \Gamma_j\le\min(1,\lambda_j u_j).
\end{equation}
In particular $F_j\le (1-(t_j+\tau)/u_j)_+$.

\paragraph{An initial bound without a search.}
Let $\sigma=.0938$, $W_*=\max_i w_i$ and $U=(D_*+.56)/\sigma$.
Summing the spacings on the two sides of a letter of maximum wait
gives $2(.453+\sigma W_*)\le2+2D_*$. At an endpoint use rank zero or
$N+1$ as boundary, since the distance to that boundary is at least
the wait. Thus $W_*\le U$.

Take $\tau=0$. For $1\le j<m$ put
\[
 X_j=\sum_{i=2}^j(F_i)_+,\qquad
 A(X)=.66(1+4\sigma X/64)^{64}.
\]
We claim $A(X_j)\le\min(t_j,U)$. The base case follows from
$t_1\ge.66$ and $U\ge1$. At a positive increment $b=F_j$ we have
$t_j<u_j\le U$ and $b\le1-t_j/u_j$. Using $(u_j-2t_j)^2\ge0$,
\[
             4\sigma b t_j\le\sigma u_j\le t_j-t_{j-1}.
\]
Bernoulli's inequality yields
\[
 \frac{A(X)}{A(X+b)}=
 \left(1-\frac{4\sigma b}{64+4\sigma(X+b)}\right)^{64}
 \ge 1-4\sigma b .
\]
This proves the induction step. A zero increment is immediate.
If $m=1$ then $D_*=0$. Otherwise $X=X_{m-1}\ge D_*-1$ by
\eqref{cortes}. If $D_*\ge17$ then $X\ge16$, $A(16)>200$ by integer
arithmetic and
\[
 \frac{1+4\sigma X/64}{1+4\sigma\cdot16/64}
      \ge1+\frac{X-16}{200}.
\]
Bernoulli's inequality now gives $A(X)>200(1+.32(X-16))>U$,
a contradiction. Thus $D_*<17$ and $W_*<200$.

Fix $\tau=.675$ from now on. If $j>0$ and $F_j>0$, then
$\lambda_j>0$, so $m-j$ is maximal in $I$ and incomparable with its
neighbour $m-j+1$. Also $u_j>t_j+\tau$. Only indices up to
\[
                  J=2+\lceil4W/3\rceil
\]
are needed for the three bounds $W\ge W_*$ in the table below.
Indeed $(3/4-8\eps)J-1/6>W$ and we may use \eqref{salto}.

\paragraph{A local upper bound.}
Write $\lambda=\lambda_j$ and $d=t_j-t_{j-1}$.
Take $x\le t_j$, $y\le t_{j-1}$, both nonnegative, and $v\ge u_j$.
If $F_j>0$, then $A=v-x-\tau>0$. Put $R=y+\tau$.
From \eqref{cortes} and \eqref{lineas} we have simultaneously
\begin{equation}\label{limites}
 F_j\le\lambda A,\qquad F_j\le 1-\lambda(x+\tau),\qquad
 F_j\le b'+\lambda(sv-h-R).
\end{equation}
Define $C(v,x,y)$ as follows. Take the minimum of
\[
           \frac A v,\qquad\frac{.62A}{A+R+.236}
\]
and a third quantity. The first two bounds combine the first line in
\eqref{limites} with the second or with the line of intercept $.62$.
For the third bound, the slopes of the three lines from \eqref{lineas}
after subtracting $R$ are increasing and the first is negative.
If all are nonpositive use $.077$. If the sign changes, write
$-s_1\le0<s_2$ for the consecutive slopes bracketing the change
and $b_1,b_2$ for their intercepts. Use $(b_1s_2+b_2s_1)/(s_1+s_2)$.
In each case we have combined lines to eliminate $\lambda$ or used
$\lambda\ge0$. Round the result up to millionths.

\paragraph{Skipping nonpositive terms.}
Retain index zero and, in increasing order, the indices $j>0$
with $F_j>0$. The restricted sum bounds the sum in \eqref{cortes}
from above. There is no need to identify the actual retained indices.
We cover every sequence permitted by the bounds.

Suppose $D\ge D_*$ and $W\ge W_*$ are known. Let $B_j$ be the
rounding down to millionths of $\max(\psi(j),j-2D)$. Cover each wait
from $1$ to $W$ by successive intervals $[w,v]$ of width
$\delta+\lfloor\delta(w-5)_+/10\rfloor_{10^{-6}}$, truncated at $W$.
Here $\delta$ is a mesh parameter and $\lfloor r\rfloor_a$ denotes
rounding down to multiples of $a$.

After retaining $i$ we store a state $(t,a,Z)$ with $t\le t_i$, $a\le u_i$
and $Z$ an upper bound on the retained sum through that index.
At zero start with $(0,w,1-\tau/v)$, rounding the final coordinate
up to millionths. Omit it if $g(w,1)>1$, since $t_1\le1$ when $m>1$.
For $m=1$ the desired displacement bound already holds.

\begin{lema}
Let $j>i$ be the next retained index, with $u_j\in[w,v]$. If $j=i+1$, take
\[
 y=t,\qquad x=\max\{B_j,y+g(a,w)\}.
\]
If $j\ge i+2$, take
\[
 y=\max\{B_{j-1},t+g(a,1)+\lfloor\psi(j-i-2)\rfloor_{10^{-6}}\},
 \qquad x=\max\{B_j,y+g(1,w)\}.
\]
Then $y\le t_{j-1}$ and $x\le t_j$. Moreover
\begin{equation}\label{filtros}
                 x\le j,\qquad x+g(w,1)\le j+1,\qquad x+\tau<v.
\end{equation}
\end{lema}
\begin{proof}
For consecutive indices use their separation. In the other case
$t_{i+1}\ge t_i+g(u_i,1)\ge t+g(a,1)$, since the next wait is at
least one and $g$ is nondecreasing. From $i+1$ to $j-1$ there are
$j-i-2$ steps, possibly zero. Apply \eqref{salto}. The last step adds
at least $g(1,w)$. The first two filters use $t_j\le j$ and, when
$j+1<m$, $t_{j+1}\le j+1$. At $j=m-1$ use
\[
 x+g(w,1)\le t_j+u_j\le h_m\le m=j+1,
\]
since $g(w,1)\le w$ for $w\ge1$ and $u_j=w_1\le h_1$.
The last filter uses $F_j>0$.
\end{proof}

When the three filters hold, record at $j$ the state
\[
       \big(\lfloor x\rfloor_\Delta,\ w,\ Z+C(v,x,y)\big).
\]
Every initial segment of the actual retained indices has a representative
state by induction. We may replace it with any other at the same index
whose first two coordinates are no larger and whose third is no smaller.
Thus the result is the maximum $S$ of the third coordinates over
\emph{all} layers including the initial one. The final positive index
is unrestricted.

\paragraph{Reducing the calculation.}
For nonconsecutive jumps only $y$ and $Z$ matter when testing entry at
$j$. Discard any pair dominated by another with no larger $y$ and no
smaller $Z$, keeping one representative in case of equality. Before
computing $y$, apply the same rule within each layer $i$ to
$(t+g(a,1),Z)$. The lemma still applies to the representatives, since
it suffices that $y$ be a lower bound for $t_{j-1}$. For consecutive
indices we retain both the separation and the wait coordinates.

\paragraph{Calculation.}
By \eqref{cortes}, $D_*\le S-.325$. The table gives $10^6S$ and
the successive bounds obtained.
\begin{center}
\begin{tabular}{rrrrrrr}
\toprule
$W$ & $D$ & $\delta$ & $\Delta$ & $J$ & $10^6 S$ & Bound on $D_*$\\
\midrule
200&17&.50&.020&269&$2\,371\,581$&$2.046581$\\
30&2.20&.125&.006&42&$2\,045\,949$&$1.720949$\\
25&1.75&.080&.003&36&$2\,010\,178$&$1.685178$\\
\bottomrule
\end{tabular}
\end{center}
The hypotheses of each new row follow from the previous row and
$.0938W_*-.56\le D_*$. The last proves \eqref{desplazamiento}.
The recurrence in \code{uno.py} makes $1\,869\,286$ evaluations of
$C$ in the three passes. We retain $D=1.688$ below. Write
$\phi(k)=\max\{2k/3,\ 3k/4-1/6,\ k-2D\}$.
For $k\ge0$ and $i+k\le N$, \eqref{salto} and \eqref{desplazamiento} give
\begin{equation}\label{tramos}
  h_{i+k}-h_i\ \ge\ \phi(k)-8\min(k,12)\eps .
\end{equation}
Indeed, for $k\ge13$ the last line dominates since $8D-2/3<13$, and
no deduction is needed.

\section{A common bound for later codes}\label{demoradas}

Write $M(C)=\E\max_{i\in C} f_i$, with $M(\varnothing)=0$.
This section starts from \cite[Section 8]{prueba}. Including the empty
set gives the bound before a minimal element, so one rule treats all
codes. We use two finite laws of ideals about the same letter. Counting
slots yields the term $B/2$ in the first estimate below.

Fix incomparable $x<y$ and put
\[
 C=D_y,\qquad M=M(C),\qquad B=\PP(f_x<T_y),\qquad
 p=\PP(f_y<f_x),\qquad a=\PP(f_y=f_x+1).
\]
Let $m=\#\{v\in D_x:C\subseteq D_v\}$. If $m>0$ then
$C\subseteq D_x$ by transitivity. For $C=\varnothing$, $m=|D_x|$.

\begin{lema}\label{demora}
If $B\le1/4$, then
\begin{equation}\label{genB}
 h_y-h_x\ge \frac13+\frac B2+\frac{1-3B}{4-3B}(h_x-M+B)-130\eps.
\end{equation}
If $C\subseteq D_x$ and $x\le12$, then $B=0$ and we also have
\begin{equation}\label{anidada}
 h_y-h_x\ge \frac13+\frac{h_x-M+m}{4}-100\eps.
\end{equation}
\end{lema}
\begin{proof}
Work first in $Q=P\setminus\{y\}$ with uniform extension $g$.
Let $t$ be the last rank of a point of $C$ and $s$ the first rank
of a successor of $y$ in $g$. Use $0$ and $|Q|+1$ for missing
endpoints. Put
\[
 X=g_x-t,\qquad L=s-g_x,\qquad V=s-t,\qquad
 W=\min(X_+,V),\qquad \mathcal A=\{t<g_x<s\}.
\]
There are $V$ slots for $y$, giving ranks $t+1,\ldots,s$. With
$\mu=e(P)/e(Q)=\E_Q V$, summing over insertions, averaging in $Q$ and
dividing by $\mu$ gives the expectation in $P$.

There are $W$ insertions before $x$. On $\mathcal A$ there is exactly
one insertion just after $x$ and a total of $L$ after $x$. Outside
$\mathcal A$, either all insertions are before $x$ or some predecessor
of $y$ is still missing at $x$. Writing $r=1-p-B$ gives
\begin{equation}\label{tresleyes}
 \E_Q W=\mu p,\qquad
 \PP_Q(\mathcal A)=\mu a,\qquad
 \E_Q[L\mid\mathcal A]=r/a .
\end{equation}

\paragraph{The minority contribution.}
Let $A_-=\E_P\pos{f_x-f_y}$. In the $W$ insertions of $y$ before
$x$, the index $h=f_y-t$ ranges from $1$ to $W$ and $f_x-f_y=X+1-h$.
Since $W\le X$ when $W>0$,
\begin{equation}\label{minoritaria}
 \E_P[(f_y-T_y)\ind_{\{f_y<f_x\}}]
  =\frac{\E_Q[W(W+1)]}{2\mu}\le A_- .
\end{equation}
For the masses $b_j$ and tails $s_j$ in Section~\ref{rangos},
$b_j\ge a$ for $1\le j\le m+1$. In a word with $y$ just before $x$,
the $m$ points in the definition occur after completion of $C$ and
before $y$. One can move $y$ earlier by $j-1$ places and recover
the word. Log-concavity of the tails gives
$\sum_{j\ge m+1}s_j\le s_{m+1}^2/b_{m+1}$ by geometric comparison.
Summing and using $(m+1)a\le p$ gives
\[
 A_-\le mp-\binom m2a+(p-ma)^2/a
      =p^2/a-mp+m(m+1)a/2\le p^2/a-mp/2.
\]

\paragraph{The first law of ideals.}
In $Q$, given $\mathcal A$ and the set $I$ before $x$, the variables
$X,L$ depend on independent parts. The former measures the rank of the
first point of $C$ when $I$ is read backwards. Its mean is nondecreasing
as $I$ grows by the dual of Lemma~\ref{borrado}. The mean of $L$ is
nonincreasing, since it measures the first rank of a successor of $y$
in the suffix, which shrinks by deletion of an ideal. The condition
$\mathcal A$ requires that $I$ contain $C$ and avoid the successors of
$y$. By Lemma~\ref{pivote} the covariance of the two means is nonpositive.
On $\mathcal A$ we have $W=X$. By \eqref{tresleyes},
\[
 \E_P[(f_x-T_y)\ind_{\{T_y<f_x<f_y\}}]
  =\mu^{-1}\E_Q[XL\ind_{\mathcal A}]
  \le r\,\E_Q[X\mid\mathcal A]\le rp/a .
\]
On $f_x<T_y$ the contribution to the mean is at most $-B$, and on
$f_y<f_x$ it is at most $2A_-$ by \eqref{minoritaria}. Thus for
$H=h_x-M$ we get
\begin{equation}\label{Hdemora}
             H+B\le2A_-+rp/a\le p(1-B+p)/a-mp.
\end{equation}

\paragraph{The second law of ideals.}
Now work in $P$ conditional on $f_x<f_y$. Put $L'=S_y-f_x-1$.
On deleting $y$ this variable is exactly $L$. If also $T_y<f_x$, each
extension of $Q$ in $\mathcal A$ has weight proportional to $L$ from
its $L$ slots after $x$. Thus
\[
 \E_P[L'\mid T_y<f_x<f_y]
 =\frac{\E_Q[L^2\mid\mathcal A]}{\E_Q[L\mid\mathcal A]}
 \ \ge\ r/a .
\]
Conditioning only on $f_x<f_y$ makes the set before $x$ avoid $y$.
The conditional mean of $L'$ given this set is nonincreasing as the
set grows, by the same deletion of ideals in the suffix, now containing
$y$. The event $f_x<T_y$ is decreasing, as it requires the set to
omit at least one member of $C$. Lemma~\ref{pivote} implies that, for
$B>0$, the mean of $L'$ on that event is at least the mean on its
complement within $f_x<f_y$. In particular it is at least $r/a$.

For a fixed reduced word, on $T_y<f_x<f_y$ the positive distances
run from $1$ to $L$. On $f_x<T_y$ they run from $t-g_x+1$ to $L$,
with $t-g_x\ge1$. The means on the two events are therefore at least
$(r/a+1)/2$ and $(r/a+2)/2$, respectively, omitting the second if
$B=0$. Subtracting the minority contribution gives
\begin{equation}\label{Gdemora}
 h_y-h_x\ge\frac{(1-p)(1-p-B)/2-p^2}{a}+\frac{1-p+B}2+\frac{mp}2.
\end{equation}

\paragraph{Eliminating the contact uniformly.}
The upper bound in \eqref{Hdemora} and the lower bound in
\eqref{Gdemora} weaken upon replacing $p$ by $q$. As $p$ increases we
keep $ma\le q$ and the derivatives have positive and negative signs,
respectively. For $1/3\le t\le q$ write
\[
 R(t,B)=\frac{(1-t)(1-t-B)/2-t^2}{t(1-B+t)}.
\]
On $0\le B\le1/4$ the numerator is positive, the denominator is at
least $13/36$, and $0<R\le1/4$. For the last bound evaluate at $1/3$,
since the numerator decreases and the denominator increases.
Eliminating $1/a$ gives
\[
 h_y-h_x\ge (1-q+B)/2+R(q,B)(H+B)+mq(1/2+R(q,B)).
\]
We have $R(1/3,B)=(1-3B)/(4-3B)$ and
\[
     0\le-\partial_t R(t,B)\le
              \frac{1.334+1.668/4}{13/36}<5.
\]
Since $H\le h_y-M=w_y\le25$, replacing $R(q,B)$ by $R(1/3,B)$
in the second term costs at most $5(25+1/4)\eps$.
For $H+B<0$ there is no loss. Dropping the last term now gives
\eqref{genB}.

For $C\subseteq D_x$ we have $B=0$ and
$t(1/2+R(t,0))=(1-t)/(2(1+t))$. This function is $1/4$ at $1/3$
and its derivative has magnitude less than one. Also $x\le12$ gives
$H\le h_x\le12+D<14$ and $m\le11$. Thus the total loss is at most
$(1/2+5\cdot14+11)\eps<100\eps$. This proves \eqref{anidada}.

\end{proof}

\subsection{An unseen or repeated code}\label{posteriores}

Fix a prefix of labels $[n]$, $n\le12$, and suppose $D_y=C\subseteq[n-1]$
for some label $y>n$. We allow $C=\varnothing$, even if there are several
later minimal elements. Let $\beta(C)$ be the probability that $C$ is
still incomplete when the first of the labels $n,n+1,\ldots,N$ appears.
It vanishes for empty $C$. Put
\[
 A=1.0938,\quad K=2+D-.453-A/3,\quad
 L=\frac4{5A},\quad T=L(2+K)-\frac43 .
\]
\begin{lema}\label{uniforme}
For $1\le j\le n$, with $d=j-|C|$ and $b_d=5(d+3)/6$ for $d\ge3$,
$b_d=0$ otherwise,
\begin{equation}\label{retardo}
             h_j\le Lj+T+(1-L)M(C)+ b_d\beta(C)+300\eps.
\end{equation}
In particular, if a minimal element remains after $n$, then
$h_j\le Lj+T+300\eps$.
\end{lema}
\begin{proof}
Let $x=y-1$. Since $x\ge n$ and $x\notin C$, we have $x\parallel y$ and
$B=\PP(f_x<T_y)\le\beta(C)$. The label $y$ cannot belong to the added
upper chain, since there every earlier label is a predecessor.
The spacing to the right of $y$ gives, with $M=M(C)$,
\[
 Ah_y\le x+2+D-.453+(A-1)M .
\]
For $B\le1/4$, drop $B/2$ and the nonnegative contribution of $B$
inside the parentheses of \eqref{genB}. This gives
\[
 h_x\le M+\lambda(B)(x+K-M)+130\eps,\qquad
 \lambda(B)=\frac{4-3B}{A(5-6B)} .
\]
The error in \eqref{genB} has multiplier
$A\lambda(B)=(4-3B)/(5-6B)\le1$. On $[0,1/3]$, $\lambda$ is increasing
and convex with $2/3<L=\lambda(0)<3/4$ and $\lambda(1/3)<1$. Write
$u=x-j$. By \eqref{tramos} we can subtract $\phi(u)-96\eps$ from the
bound on $h_x$ to bound $h_j$.

For $d\le2$, $h_j\le j+D$ suffices since $M\ge |C|$ and
$2(1-L)+D\le T$. For $d\ge3$ put
\[
        z=(1-L)d+D-T,\qquad B_0=z/b_d.
\]
We have $0<B_0<1/4$. Indeed the ratio is increasing in $d$,
$T<3(1-L)+D$, and at $d=12$ the ratio is less than $.215$.
For $B\ge B_0$ displacement again suffices. For $0\le B<B_0$ let
$m=|C|$. Since $1-\lambda(B)\le1-L$,
\[
 h_j\le m+(1-L)(M-m)+\lambda(B)(d+K+u)-\phi(u)+226\eps.
\]
The expression $\lambda(B)(d+K+u)-\phi(u)$ is convex in $B$.
At $B=0$ it is at most $Ld+T$ since $Lu-\phi(u)$ is maximized at
$u=2$. At $B=B_0$ we claim
\begin{equation}\label{extremo}
            \lambda(B_0)(d+K+u)-\phi(u)\le d+D .
\end{equation}
Interpolating between these endpoints adds at most
$zB/B_0=b_d B\le b_d\beta(C)$ to $Ld+T$. Since $226\eps\le300\eps$,
this proves \eqref{retardo}.

To verify \eqref{extremo} extend the maximum of the three lines defining
$\phi$ to all $u\ge0$. Since $2/3<\lambda(B_0)<1$, we need only the
two vertices $u=2$ and $u=8D-2/3$. There it suffices to check
nonnegativity of
\[
 P_u(d)=A(5b_d-6z)(d+D+3u/4-1/6)-(4b_d-3z)(d+K+u).
\]
The two quadratics have positive leading coefficients.
For $u=2$, $P_2(3)>0$ and $P_2'(3)>0$. For $u=8D-2/3$ the
discriminant is negative. These rational checks are included in
\code{comprobar_recta} in \code{arbol.py}.
\end{proof}

\section{Conditional insertion with an arbitrary exterior}\label{insercion}

The insertion argument of \cite{prueba} allows part of the order to have
unbounded size. We give a version with costs on ideals and on transitions
between them. We establish the sign by direct induction on the number of
exterior letters.

\subsection{Requirements of an exterior letter}
Fix an ideal $I$ of $n$ letters indexed in a linear extension of the
partial order. They need not be the first $n$ labels. Call the letters
of $I$ \emph{named} and the rest \emph{exterior}. Fix the order of the
exterior letters in the extension. There will always be at least one.
Let $K_t$ be the union within $I$ of the predecessors of the first $t$
exterior letters in this order. These ideals form an inclusion chain,
possibly with repetitions.

Before each step we know the ideal $J\subseteq I$ of named letters
already seen. We can emit any unused named letter with all predecessors
in $J$. We can emit exterior letter $t$, when it is next, if
$K_t\subseteq J$. These are all restrictions, since no exterior letter
precedes a named letter in the partial order. Each resulting word is a
distinct extension, with the same conditional weight. We specify a
family of nonempty ideals of $I$, called \emph{gates}, such that $K_1$
contains at least one gate. We justify this property in each application.

\subsection{Scores}\label{operadores}
We use linear combinations of the following variables.
\begin{itemize}
\item $R_J$ counts the steps, named or exterior, leaving state $J$.
The coefficient of $R_I$ is always zero. For nonempty $C\subseteq I$,
$\max_{i\in C} f_i$ is the sum of $R_J$ over $C\not\subseteq J$
and $\min_{i\in C} f_i$ is the sum over $J\cap C=\varnothing$.
\item $T_{J,i}$ indicates the transition from $J$ by named letter $i$.
The inversion $f_j<f_i$ is counted by summing $T_{J,j}$ over $i\notin J$.
\item $S_J$ indicates that the set of letters before the first exterior
letter is exactly $J$. This specifies a set without prescribing the
order of its letters.
\end{itemize}
The score has the form
\begin{equation}\label{puntuacion}
 F=C_0+\sum_J \rho_J R_J+\sum_{J,i}c_{Ji}T_{J,i}+\sum_J s_J S_J.
\end{equation}
If a dummy minimum is present the variables are counted in the augmented
order. We subtract one to recover an original rank.

\paragraph{Representing $\beta(C)$.}
If $I=[n]$ and $C\subseteq[n-1]$, the order of the first block given
its set $J$ is uniform on $J$. Replacing one extension of $J$ by
another leaves the rest unchanged. Let $a(J,C)$ count those extensions
in which $C$ is completed before label $n$ and by the end of the block.
It is zero for $C\not\subseteq J$, and $e(J)$ when $C\subseteq J$ and
$n\notin J$. If $C\subseteq J$ and $n\in J$, count by imposing $i$
before $n$ for every $i\in C$. Thus
\begin{equation}\label{marca}
 \beta(C)=\sum_J\left(1-\frac{a(J,C)}{e(J)}\right)\E S_J .
\end{equation}
Empty $C$ requires no computation.

Each score is a positive combination of quantities of nonpositive
expectation under the hypotheses of its branch, with errors deducted
as specified in Section~\ref{pruebas}. Coefficients, including the
constant, can be rounded down since all displayed variables are
nonnegative. We will verify that the \emph{sum} of $F$ over reinsertions
is positive for every possible exterior order. Averaging then gives a
contradiction. The initial expectation bounds apply only before
conditioning. The code hypotheses are properties of the order and
of the list of means. They do not restrict the random extension.

\subsection{Induction on the exterior}
Read an extension as an initial block of named letters followed
repeatedly by an exterior letter and a possibly empty block of named
letters. Each step from $J$ costs $\rho_J$. A step by $i$ costs an
additional $c_{Ji}$. For ideals $J\subseteq H$ of $I$, let $e_{JH}$
count extensions of $H\setminus J$ and let $b_{JH}^*$ be the sum of
their named step costs starting from $J$. In particular $e_{JJ}=1$
and $b_{JJ}^*=0$.

At each state keep a pair $(u_J,v_J)$ giving count and total score.
The initial vector accounts for all first blocks, including the
constant and the mark for the exact block. Its count at $J$ is $e(J)$.
Propagate named costs from the empty ideal and only then, for each
$J$, add $s_J e(J)$ at that state.

An exterior letter of requirement $K$ and its following block act by
a linear operator $T_K$. From each $J\supseteq K$ add to every
$H\supseteq J$ the pair
\[
 \left(e_{JH}u_J,\ e_{JH}(v_J+\rho_J u_J)+b_{JH}^*u_J\right).
\]
All other states contribute nothing. After the last exterior letter
the desired sum is the second coordinate at $I$. Requirements $K=I$
form a terminal segment and leave that coordinate unchanged.

Hereafter $T$ with a single set subscript denotes an operator.
Write $T_K=E_K+N_K$, where $E_K$ keeps the states containing $K$ and
zeros the rest. Thus $N_K$ keeps the strict transitions of $T_K$
and on its active diagonal adds just $(0,\rho_Ju_J)$.

Call proper requirements containing a gate admissible. For a vector
of pairs $x$ and a weakly increasing word $w$ of such requirements,
write $A(w,x)$ for the final second coordinate at $I$ after reading
$w$ from $x$. If $K$ is contained in every letter of $w$, then
\begin{equation}\label{diferencia}
 A(Kw,x)=A(w,T_Kx)=A(w,x)+A(w,N_Kx).
\end{equation}
Indeed $A(w,E_Kx)=A(w,x)$ because the first letter of $w$ already
discards those states, and for empty $w$ only $I$ is read.
It suffices to show that the difference is nonnegative, or to examine
the full step $T_K$ where the difference might be negative.

\paragraph{A local criterion for differences.}
For each row check that $\rho_J\ge0$ at every state containing a gate.
On these states compute backwards
\[
 L_I=0,\qquad
 L_J=\rho_J+\min_{H\supsetneq J}
       \left(\left\lfloor b_{JH}^*/e_{JH}\right\rfloor+L_H\right).
\]
Counts remain nonnegative under $N_K$ and $T_K$. Suppose that $x$ satisfies
\begin{equation}\label{local}
     v_J+L_Ju_J\ge0\qquad (K\subseteq J\subsetneq I).
\end{equation}
Then $N_K x$ satisfies the inequality at every state containing a gate,
\emph{including} $I$. For a strict transition from $J$ to $H$,
the second coordinate plus $L_H$ times the first is
\[
 e_{JH}\big(v_J+(\rho_J+b_{JH}^*/e_{JH}+L_H)u_J\big)
       \ \ge\ e_{JH}(v_J+L_Ju_J).
\]
For the diagonal of $N_K$ use $\rho_J\ge0$, even at $I$. Summation
preserves the property. From this point on so do full steps, since
$E_K$ merely selects states. Thus $A(w,N_Kx)\ge0$ for every continuation.

\begin{lema}[Verification rule]\label{regla}
A node receives a vector $x$ of nonnegative counts and arbitrary totals,
a set $U$ of admissible requirements and a threshold $c\ge0$.
Require $v_I\ge c$. For each $K\in U$, with
$U_K=\{H\text{ admissible}:K\subseteq H\}$, require one of the
following justifications.
\begin{enumerate}
\item Condition \eqref{local} holds for $K$.
\item The node $(N_Kx,U_K,0)$ is verified.
\item The node $(T_Kx,U_K,c)$ is verified.
\end{enumerate}
If there exists a finite tree of such justifications, then $A(w,x)\ge c$
for every weakly increasing word $w$ over $U$.
\end{lema}
\begin{proof}
Induct on the tree height and, within each node, on the word length.
The empty word gives $v_I$. For $Kw$ the length induction at the same
node gives $A(w,x)\ge c$. In the first case the local criterion gives
$A(w,N_Kx)\ge0$. In the second the height induction gives this because
$w$ is over $U_K$. In both cases use \eqref{diferencia}. In the third
case the height induction directly gives $A(w,T_Kx)\ge c$.
\end{proof}
At the root use the initial vector, the set of all admissible
requirements and $c=1$. If the first requirement is already $I$, use the
empty word. The height bounds only the size of the justification.
Each letter may repeat arbitrarily often.

\subsection{A branch that can be checked by hand}\label{ejemplo}
Consider the prefix $(0,0,2,6)$ with two minimal elements in the entire
order. Within the four letters, $1$ is isolated and $2\prec3\prec4$.
For \emph{every} exterior word we show that the conditional mean of
\[
                        6 f_1+f_4
\]
is at least $15$. The only minimal elements in this branch are $1,2$,
so $a_1=1-q_{12}\ge1-q$ and $h_1\le3/2+3\eps$ by \eqref{riesgo}.
Since $h_4\le 4+1.688$, the overall mean is at most $14.688+18\eps<15$.
This contradiction eliminates the branch directly.

For each named letter its exterior successors bound the number of
exterior letters that may precede it in the fixed exterior order.
Call this bound its deadline. Fix the number $t$ of exterior letters
before $4$. If $1$ follows the first exterior letter, then $f_1\ge2$
and $f_4\ge3$, which suffices. Consider the reinsertions with $1$ before
all exterior letters. For $t=0$ these are the four insertions into
the chain $234$, with mean rank $5/2$ for $1$.

For $t\ge1$ let $c$ be the smaller of $t$ and the deadline of $3$.
The numbers of exterior letters before $2$ and $3$ satisfy
$0\le a\le b\le c$, with the additional bound on $a$ given by the
deadline of $2$. Let $r$ count zeros in $(a,b)$. There is one pair with
$r=2$, there are $c$ with $r=1$, and $s\le c(c+1)/2$ with $r=0$.
Each pair admits $r+1$ positions for $1$ and has $f_4=4+t$. Thus the
mean of $r$, counting all these reinsertions, is
\[
 \frac{6+2c}{3+2c+s}\ \ge\ \frac{4}{c+2}\ \ge\ \frac4{t+2}.
\]
The mean rank of $1$ for each pair is $1+r/2$, so the required mean
in the group is at least
\[
       10+t+\frac{12}{t+2}
        =15+\frac{(t-1)(t-2)}{t+2}\ge15.
\]
The last step uses integrality of $t$. Every partition has preserved the
multiplicities of the admissible extensions.

\section{The three prefix trees}\label{arbol}

A prefix of length $n$ is the list $(d_1,\ldots,d_n)$ of codes of the
first $n$ labels. Each continuation uses an ideal of $[n]$ as its next
code, since all predecessors have earlier labels. We identify a code
with its bit mask. In particular $0$ denotes a minimal element,
$1$ the set $\{1\}$, $2$ the set $\{2\}$, and $3$ the set $\{1,2\}$.

At each node record the prefix, the codes forbidden at later labels,
and the codes guaranteed to occur later. We either exclude a node
using a score \eqref{puntuacion} or extend the prefix in all remaining
ways. We first give the common rule and then describe the roots.

\subsection{The ideal and the allowed inequalities}\label{fichas}
When all minimal elements have been seen we use $I=[n]$. Every letter
before the first exterior one in an extension is named. Thus the
predecessors of that exterior letter form an ideal of $I$ whose code
is allowed. Take as gates all inclusion-minimal ideals among the
allowed choices. They are nonempty because $0$ is forbidden.
If no gate remains, there can be no such extension.

When a minimal element remains unseen, adjoin a global minimum below
the whole order and include it in $I$ with the $n$ labels. The singleton
ideal of the new minimum is the only gate. Ranks increase by one and
the original waits are unchanged. The following inequalities always
refer to the order before this addition.

\begin{itemize}
\item For every recorded label $i$ we have $h_i\le i+D$.
If there are exactly two minimal elements, the one other than $1$ comes
first with probability at most $q$. Thus $a_1\ge1-q$ and by
\eqref{riesgo}, $h_1\le1/(1-q)\le3/2+3\eps$.
\item If $i$ has recorded successors, $h_i+w_i$ is at most the expected
first rank among them. All predecessors of $i$ are recorded and
$w_i=h_i-\E T_i$.
\item For $i<j$ use \eqref{tramos}. For incomparable pairs we allow
$3q_{ij}\le1+3\eps$, both lines in \eqref{separacion} and the second
bound in \eqref{contacto}. When $D_j\subseteq D_i$ also use
\eqref{anidada}, since then $i\parallel j$.
\item For a guaranteed later code $C\subseteq[n-1]$ use \eqref{retardo}
with \eqref{marca}. In particular, if a minimal element remains, use
$\min(i+D,Li+T)+300\eps$ as an upper bound on $h_i$.
\end{itemize}
Write each inequality with right side zero and sign $\le$. Replace means
by variables as in Section~\ref{operadores}. Form scores with positive
integer weights and the rounding of Section~\ref{pruebas}.

\subsection{The first tree and the minimal elements}\label{minimas}
\begin{prop}\label{principio}
The only minimal elements are $1,2$ and $D_3=\{1\}$.
\end{prop}
\begin{proof}
The first tree, \code{minimales}, starts at $(0)$. Label $1$ is minimal
and another minimal element must occur by the initial reduction. The
only extra datum at a node is a bit indicating whether a later minimal
element exists. It starts at one. Appending a nonempty code preserves
the bit. With bit zero the empty code is forbidden. With bit one we
also allow the empty code with both values of the new bit, according
as the newly appended minimal element is or is not the last one.

We reserve just the prefix $(0,0,1)$ with bit zero. At every other
node without a combination, require all children just described.
The table in Section~\ref{recuento} records the traversal. There are
$2\,304$ combinations and all have strictly positive sum for each
exterior word. By averaging, each excludes its case as in
Section~\ref{insercion}. Only the reserved prefix remains.
\end{proof}

Call a letter whose only predecessor is $1$ a child. We now know that
$3$ is a child. We separate the cases of one child and of at least two.

\subsection{The one-child case}\label{unico}
Suppose $3$ is the only child. Write $P(u)$ for the probability of
starting an extension with the word $u$. Every extension starts with
$2$, $12$ or $13$. By interchange and the inversion bounds,
\[
 P(2)=q_{12}\le q,\quad
 P(12)=P(21)\le P(2),\quad P(13)=q_{23}\le q.
\]
Since these three events partition the extensions, their probabilities
lie in $[1/3-2\eps,1/3+\eps]$. In particular $P(2)-P(21)\le3\eps$.

A letter $v$ whose predecessor set is contained in $[3]$ has
\[
 h_v=w_v+\E T_v\le25+h_1+h_2+h_3\le25+6+3D<37 .
\]
When available, it comes next with conditional probability at least
$1/73$ by \eqref{riesgo}. If a letter of code $2$ existed, it could
follow $2$ with joint probability at least $(1/3-2\eps)/73>3\eps$.
This contradicts the preceding bound. Thus code $2$ is excluded.

\begin{lema}\label{bifurca}
Among labels after the third there is a letter of code $3$ and another
of code $5$.
\end{lema}
\begin{proof}
The codes denote the ideals $\{1,2\}$ and $\{1,3\}$, respectively.
After $12$, label $3$ and the letters of code $3$ are available.
After $13$, label $2$ and the letters of code $5$ are available.
The numbers of extensions beginning $123$ and $132$ are equal since
they leave the same order to complete. Therefore
\[
 \big|(P(12)-P(123))-(P(13)-P(132))\big|\le3\eps .
\]
Each difference vanishes if its code is absent and is at least
$(1/3-2\eps)/73$ if the code is present. Thus either both codes occur
or both are absent. If both were absent, every minimal element after
deletion of $[3]$ would have code $7$, since codes $0,1,2,3,5$ are
excluded at later labels. Every remaining point would then be above
$[3]$, contradicting the reduction in Section~\ref{base}.
\end{proof}
The argument uses the three openings of Bai and Chan \cite{bai}.
The uniform wait bound distinguishes absence from occurrence with a
small probability.

\paragraph{An alternative using only $h_v\le37$.}
For the formal verification we use the following count. Let $A$ be the
probability of one of the openings $2,12,13$, and $E$ the probability
of the same opening followed by a letter of code $2,3,5$, respectively.
If a letter $v$ of the corresponding code exists, then
\[
                     256A\le 256^2 E+37 .
\]
Indeed, when $v$ occurs among the first $256$ letters of the remainder,
move it to the start of the remainder and record its old position.
This is an injection, as it is already available and the position
recovers the original word. The remaining part has probability at most
$37/256$ by the expected rank bound. Hence $E>3\eps$ whenever the
code is present, which is all this branch requires.

\subsection{The other two trees}
Both start at $(0,0,1)$ with no further minimal elements.
\begin{itemize}
\item In \code{unico}, codes $1$ and $2$ are also forbidden.
Lemma~\ref{bifurca} guarantees the later occurrence of those codes
in $\{3,5\}$ not yet in the prefix.
\item In \code{varios} at least two children exist. While only one
has been seen a later occurrence of code $1$ is guaranteed.
There is an extra split when label $4$ is the second child. If no
further child exists, code $1$ is forbidden from then on. If at least
a third exists, code $1$ is guaranteed while only two children have
been seen. In this branch the bit at the node records the existence
of the third child.
\end{itemize}

At each node examine the list of combinations in order. Each may use the
guaranteed future occurrences and at most one extra hypothesis that
a code $C$ will occur later. A contradiction under this extra hypothesis
forbids $C$ at all later labels. Recompute the gates for the next
combination. With no extra hypothesis the contradiction excludes the
node. If the list ends without excluding the node, verification fails
unless all gates have been exhausted. At nodes without a list require
coverage of all extensions compatible with the starting prohibitions.

\subsection{Counts and contradiction}\label{recuento}
The table counts combinations by the real prefix length before any
addition of a global minimum. In the first row there is one combination
per terminal node. The other rows include successive combinations at
the same node.
\begin{center}
\small
\setlength{\tabcolsep}{3.8pt}
\begin{tabular}{lrrrrrrrrrrr}
\toprule
Tree&3&4&5&6&7&8&9&10&11&12&Total\\
\midrule
\code{minimales}&1&37&184&475&660&465&392&90&0&0&2304\\
\code{unico}&0&0&0&63&320&877&1049&415&314&94&3132\\
\code{varios}&0&0&15&233&1290&4271&2204&1113&64&0&9190\\
\bottomrule
\end{tabular}
\end{center}
The $14\,626$ certificates correspond to $2\,304$, $2\,882$ and
$8\,279$ terminal nodes, respectively.

In every row the conditional sum of the score is strictly positive by
the calculation in Sections~\ref{insercion} and \ref{pruebas}.

\begin{proof}[Conclusion of Theorem~\ref{general}]
The component considered in Section~\ref{base} would determine at
least one applicable combination in the three trees according to its
actual codes and later occurrences. The score for this combination
would have nonpositive expectation and also strictly positive expectation
by averaging over exterior words. This is impossible.

Thus for $\delta\le q$ all components are singletons or copies of $2+1$.
If the order is not a chain, at least one copy of $2+1$ occurs and
concatenation gives exactly $1/3$. Every other nonchain has $\delta>q$.
\end{proof}

\section{Verifying the combinations}\label{pruebas}
Work in \code{formal/brightwell-kernel} in the supplement. The Lean files
are in \code{lean} and the Python modules in \code{src}. Three files in
\code{certificados} supply weights and branch data. To check these with
Python 3.9 or later and its standard library, run
\begin{center}
\code{python3 -B -S revisar.py}
\end{center}
The procedure works offline. The sign checks use arbitrary-precision
integers. The counts below give reference values for a replay.

\subsection{Rank bounds and data checks}
\begin{enumerate}
\item \code{margen.py} checks the constants and the losses involving
$\eps$. The file \code{separacion.py} generates and checks the rational
bounds for pairs. The file \code{tramos.py} checks convexity through
coefficient signs, the endpoint inequalities and the sums of the three
explicit rows of Section~\ref{caminos}.
\item \code{uno.py} verifies the three lines in \eqref{lineas} and
performs the recurrence in Section~\ref{unideal}.
\item \code{arbol.py} reconstructs the continuations required at each
node and checks the hypotheses of the combinations. It computes the
coefficients using \code{formas.py}. The file \code{contraste.py}
derives coverage and scores by another method.
\item \code{induccion.py} checks Lemma~\ref{regla}. For each requirement
it tries the local criterion, then the difference, then the full step.
Failure on the last option prevents acceptance of the node.
\end{enumerate}

\subsection{Error budget and rounding}\label{redondeo}
For each inequality let $F_i$ be the left side after moving all terms
to one side with sign $\le$, \emph{except} those in $\eps$. Thus
$\E F_i\le E_i\eps$. In the table $k$ denotes the difference of labels.
With two minimal elements the exception in the rank row applies only
to the first.
\begin{center}
\small
\begin{tabular}{llrrl}
\toprule
Key&Inequality&Uses&$E_i$&Basis\\
\midrule
\code{h}&Rank&$15\,531$&$0,3,300$&\eqref{desplazamiento}, \eqref{riesgo}, \eqref{retardo}\\
\code{sig}&First successor&$6\,124$&0&\eqref{wi}\\
\code{gap}&Separation&$1\,316$&$8k$&\eqref{tramos}\\
\code{nido}&Nested predecessors&$11\,450$&100&\eqref{anidada}\\
\code{sum}&Two waits&$9\,292$&0&\eqref{separacion}\\
\code{wait}&One wait&$2\,478$&0&\eqref{separacion}\\
\code{p5}&Inversion line&$1\,728$&1&\eqref{contacto}\\
\code{r}&Later code&$6\,673$&300&\eqref{retardo}, \eqref{marca}\\
\code{q}&Inversion&$36\,769$&3&\eqref{orfin}\\
\bottomrule
\end{tabular}
\end{center}
For \code{h} use $300$ if any minimal element remains, $3$ for the
exception above and zero otherwise. For \code{q} the variable is
$3\ind_{\{f_j<f_i\}}-1$. For \code{p5} it is
$f_i-f_j+7/3-5\ind_{\{f_j<f_i\}}$ for incomparable $i<j$.
For \code{gap} use $f_i-f_j+\phi(j-i)$. The other terms follow
directly from the indicated equations.

Write $F_i=\sum_\nu a_{i,\nu}X_\nu$ as in \eqref{puntuacion},
including the constant coordinate $X_0=1$. For positive integer weights
$m_i$ we use exactly
\begin{equation}\label{entera}
 F=\sum_\nu\Big(\sum_i m_i\lfloor30000 a_{i,\nu}\rfloor\Big)X_\nu
       -\left\lceil\frac{3\sum_i m_i E_i}{10000}\right\rceil .
\end{equation}
All variables are nonnegative and $30000\eps=3/10000$. Thus
$\E F\le0$. Round coefficients before summing the elementary rows.
Round the error just once at the end, always against the positivity
to be proved.

Each intermediate line gives $n$, the $n$ codes, the number of gates,
their masks and the coefficients $\rho,c,s,C_0$ of \eqref{puntuacion}.
The ideals run in increasing mask order, including empty and full.
For $c$, within each ideal visit the available letters in numerical
order. Check that $\rho_I=0$.

\paragraph{Independent parsing and coefficient check.}
The program \code{contraste.py} reads the tables without importing
other project modules. It groups terminal nodes of maximal depth with
the same parent, requires exactly all possible continuations and
replaces them with the parent. It repeats until the prescribed roots
are reached. It checks prohibitions and required occurrences and
derives coefficients using indicator tables with common denominators.
For \eqref{marca} the first program counts by last letter and the second
by possible sets before $n$ in the extension of $J$. Compare all integers
with row multiplicities.

\paragraph{Finding weights.}
One search method samples exterior words $z$, computes the mean
$a_{i,z}$ of $F_i$ over all reinsertions for each word, and maximizes
$\eta$ subject to $x_i\ge0$, $\sum x_i=1$ and
\[
  \sum_i x_i a_{i,z}\ge\eta,\qquad
  \sum_i x_i \rho_{i,J}\ge\lambda\eta
\]
for proper states $J$ containing a gate. Here $\rho_{i,J}$ is the
elementary rate at that state. Try several values of $\lambda>0$ to
encourage \eqref{local}, and various roundings to integer weights.
The proof uses only the supplied weights, verified without sampling
or optimization.

\subsection{Counts and checks}
The table counts calls of \code{induccion.py} passing the threshold
at $I$, including attempts later discarded. Column $T$ counts full
step attempts. The root has depth zero.
\begin{center}
\small
\begin{tabular}{lrrrrr}
\toprule
Tree&Rows&Terms&Nodes&$T$&Depth\\
\midrule
\code{minimales}&$2\,304$&$10\,532$&$139\,190$&$61\,095$&170\\
\code{unico}&$3\,132$&$18\,262$&$6\,381\,104$&$5\,738\,609$&247\\
\code{varios}&$9\,190$&$62\,567$&$28\,919\,835$&$24\,606\,846$&695\\
\midrule
Total&$14\,626$&$91\,361$&$35\,440\,129$&$30\,406\,550$&695\\
\bottomrule
\end{tabular}
\end{center}

\paragraph{Additional implementations.}
The program \code{control/rectangulo.cpp} repeats \eqref{cortes}
without jump compression or dominance across cells. Its $114\,369\,769$
local evaluations give the same three sums.

The command \code{python3 -B -S audit.py} reads the rows from the Lean
sources, matches the codes, restrictions and weights against the three
trees and checks the chosen steps using signed integers. This gives
a way to follow the shorter proof described below.

\subsection{Verifying the computations in the Lean kernel}
In \code{lean/Sah52.lean}, \code{PosetGap.theorem_one} takes a finite
type with a partial order and two incomparable points. The uniform law
is constructed by filtering permutations of the type. The balance
constant is the maximum of rational minority probabilities. The theorem
gives a pair in the closed interval, the lower bound on $\delta$, the
characterization of equality and the strict gap in Theorem~\ref{general}.
In \code{PosetGap.sah_conjecture} the existential quantifier on the
constant precedes the universal quantifier on the poset. Every chain,
including the empty one, is an ordinal sum of singletons.

The proof includes the argument for the Kahn--Saks inequality in
Appendix~\ref{af}, the probability bounds, rounding, branch coverage
and ordinal decomposition. The two finite calculations have closed
proofs that the kernel checks by reduction. We describe what it has
to check in each case.

\paragraph{Displacement.}
For Section~\ref{unideal} it suffices to cover all possible states by
a list at each index $j$. Here $S$ denotes an upper bound on the sum
of $F_0$ and all subsequent positive terms. Each entry gives lower
bounds on $t_j$ and $u_j$ and an upper bound on that sum through $j$.
At index zero use the initial intervals and the bound $1-\tau/v$.
For a positive term at $j+1$, cover $[1,W]$ by contiguous intervals
$[w,v]$ that may depend on the entry. Set $y=\max(t,B_j)$,
$x=\max(B_{j+1},y+g(a,w))$, with $t,a$ the two lower bounds and
$g$ rounded down. Unless \eqref{filtros} discards the interval, require
a next entry with its first two bounds at most $x,w$ and the third at
least $Z+C(v,x,y)$.

For a nonpositive term keep or raise the upper bound on the sum.
Upon entering a run of such terms add $g(a,1)$ rounded down to the
time lower bound. Use $1$ as the lower bound on the waiting time.
After a further $r$ uncharged steps we may add, in millionths,
\[
  666666\min(r,2)+749999\max(r-2,0)
      \ \le\ \lfloor10^6\psi(r)\rfloor .
\]
This cumulative bound from entry follows from \eqref{salto}. We
maintain it for every remaining horizon, which lets us advance one
step at a time.

\begin{center}
\small
\begin{tabular}{rrrrr}
\toprule
$W$ & States & Intervals & Bound on $10^6 S$ & Bound on $D_*$\\
\midrule
200 & $6\,651$ & $20\,316$ & $2\,525\,000$ & $2.20$\\
30  & $1\,431$ & $9\,898$ & $2\,075\,000$ & $1.75$\\
25  & $2\,056$ & $22\,994$ & $2\,013\,000$ & $1.688$\\
\bottomrule
\end{tabular}
\end{center}
We count the initial intervals and the states in layers $0$ to $J-1$.
From $J$ onwards no term can be positive. Induction on $j$ and
$D_*\le S-.325$ give \code{Relay.displacement} under the Kahn--Saks
inequality, proved in \code{GapKS.kahn_saks}.

\paragraph{Insertions.}
To shorten the test in Lemma~\ref{regla}, for each $K$ we require one of
the following bounds to hold for \emph{all} increasing continuations $w$,
regardless of their first letter,
\[
  A(w,N_Kx)\ge0 \quad\text{or}\quad A(w,T_Kx)\ge c .
\]
The choice is made before $w$ is known. When applying
\eqref{diferencia} we do use that $K$ is contained in the subsequent
letters. The argument of the lemma still gives the conclusion.

\begin{lema}\label{dominada}
Let $K\subsetneq H$ and suppose that $v_J+L_Ju_J\ge0$ whenever
$J\supseteq K$ and $J\not\supseteq H$. A justification of $H$ works
for $K$ with the same choice of operator.
\end{lema}
\begin{proof}
For $M=N,T$ we have
\[
  M_Kx=M_Hx+M_K(x-E_Hx).
\]
At states containing $K$ the vector in parentheses vanishes or satisfies
the local inequality. The local criterion and preservation under full
steps give $A(w,M_K(x-E_Hx))\ge0$. Add the two contributions.
\end{proof}
Thus we may refer a requirement to a strictly larger one. Moreover,
after applying $M_K$ the vector is supported only on states containing
$K$. Any requirement $B$ can then be replaced by $B\cup K$. If the union
is $I$, the threshold at $I$ suffices since $\rho_I=0$. Otherwise it
suffices to run through the requirements containing $K$.
The first reduction terminates by strict inclusion.

If only $I$ lies strictly above $K$, then $e_{KI}=1$. While $K$ remains
active its count stays fixed and its total increases by $\rho_Ku_K$
per step. Once lost, it never returns. The result for $T_K$ and
any continuation is, for some integer $t\ge1$,
\[
 v_I+t a+\binom{t}{2} b,\qquad
 a=v_K+(\rho_K+b^*_{KI})u_K,\qquad b=\rho_K u_K\ge0.
\]
We test the bound for all $t\ge0$. If $a\ge0$, use $t=0$.
If $a<0$, require $b>0$ and take $t=\lceil-a/b\rceil$,
since the forward difference is $a+tb$.

\paragraph{Arithmetic of the verification.}
We reconstruct $e_{JH}$ and $b^*_{JH}$ by first letter over ideals,
as well as the count used in \eqref{marca}. We check the potentials
and transitions. The vector stores $u_J$ together with
$q_J=v_J+(2^{60}+L_J)u_J$. Comparing $q_J$ with $2^{60}u_J$ gives
the sign in \eqref{local}. For a strict transition of $N_K$ the
coefficient pair is
\[
 (e,p)=\left(e_{JH},\,b^*_{JH}+e_{JH}(\rho_J+L_H-L_J)\right),
\]
and on the diagonal it is $(0,\rho_J)$. With $R=2^{176}$,
the first two base-$R$ digits of $(u_J+Rq_J)(e+Rp)$ are precisely
$u_J e$ and $q_J e+u_Jp$.

Allocate $576$ bits per destination. We require $u_J<2^{77}$,
$0\le q_J<2^{142}$, $0\le e\le 2^{20}$, $0\le p\le2^{70}$ and
sum at most $128$ products. Thus the first two sums each fit in
$176$ bits and the third in the remaining $224$ bits. Clear the
third, and for $T_K$ add the restricted identity. The formal proof
justifies the bounds, the absence of carries between destinations
and recovery of the signed results.

\begin{center}
\small
\begin{tabular}{lrrrr}
\toprule
Tree & Nodes & Full steps & Quadratics & Depth\\
\midrule
\code{minimales} & $42\,682$ & $5\,642$ & $8\,452$ &21\\
\code{unico} & $275\,282$ & $45\,010$ & $75\,508$ &91\\
\code{varios} & $1\,886\,184$ & $300\,290$ & $500\,313$ &106\\
\midrule
Total & $2\,204\,148$ & $350\,942$ & $584\,273$ &106\\
\bottomrule
\end{tabular}
\end{center}
Only the chosen branches count here. A quadratic settles one letter
without creating another node. The $14\,626$ rows together with the
coverage of the three trees give \code{Bulk.Sheets.exhausted}.
The size of the data bounds the work of verification. The length of
the exterior word remains arbitrary.

The command \mbox{\code{sh verify.sh}} rebuilds the proof with Lean 4.36 and
Mathlib. The option \mbox{\code{--external}} also exports seven theorems
and their dependencies for replay with the Lean kernel, Lean4Lean and
Nanoda. The only axioms used by the final statements are \code{propext},
\code{Classical.choice} and \code{Quot.sound}.

\paragraph{An integer statement.}
The statement of \code{PosetGap.finite_counts} uses only standard
notions. Let $N$ be the number of strictly increasing bijections from
the poset to the chain of the same size, and $C$ the number of those
putting $x$ before $y$. For instance the gap conclusion requires a
pair with
\[
  100000003\,N < 300000000\,C < 199999997\,N
\]
if some pair satisfies $N<3C<2N$. Absence of such a pair is equivalent
to every point being comparable to all points or lying in a copy of
$2+1$ with every outside point entirely below or above it.
The equivalence of the two descriptions is proved in
\code{Components.lean} and \code{Location.lean}.

\paragraph{Reading a row.}
Each entry in \code{Kernel/Box*.lean} gives the prefix, excluded
and required codes, the list of weights with their labels, the
potentials, the operator choices and a depth limit. Read the
potentials in groups of $64$ bits, starting with $I$ at the low end
and moving in decreasing mask order. Subtract $2^{60}$ from each
group. Read the operators bit by bit starting at the second least
significant bit, in depth-first order. Zero indicates $N$, one
indicates $T$. A local justification, an application of
Lemma~\ref{dominada} or a quadratic consumes no bit.

For instance the row in Section~\ref{filareal} uses the hexadecimal
integer \code{0x18}. The five choices are $0,0,1,1,0$. After $N_1$
the only proper state with $v_J+L_Ju_J<0$ is $3$. By
Lemma~\ref{dominada}, treating requirement $3$ covers $1$ as well.
Besides the root, the shorter tree contains the nodes
\[
  N_1,\qquad N_1N_3,\qquad T_3,\qquad T_3T_3,\qquad T_3T_3N_3.
\]
The last value at $I$ is $2\,086\,887\,050$. All values can be
checked against the table in that section.

\paragraph{Testing the sign near zero.}
Take $1\prec2$ with gate $\{1\}$ and $z$ exterior letters of requirement
$\{1\}$. If $k$ precede $2$ then $R_{\{1\}}=k+1$.
For integers $a\ge0$ and $b$,
\[
 \sum_{k=0}^z\left(2(k+1)-2a-4+
   ((a+1)(a+2)+b)\ind_{\{k=0\}}\right)=(z-a)(z-a-1)+b.
\]
The integer minimum is $b$, attained at $z=a,a+1$.
The file \code{frontera.py} requires rejection for $b=-1,0$ and
acceptance for $b=1$ at eight values of $a$, including $700$.

\subsection{Tracing a row with two full steps}\label{filareal}
In the first tree take $(0,0,2)$ with another minimal element pending.
The three weights in the table are $27279,72700,21$. For the original
ranks $x,y,z$ of the three letters and the indicator $i$ of the
inversion $y<x$, the expressions before the error deduction are
\[
 z-40316/9115,\qquad 3i-1,\qquad (15x-12y+4)/12.
\]
These follow from \eqref{retardo} with $C=\varnothing$, the choice of
labels and \eqref{anidada}. Their error coefficients are $300,3,100$.
The deduction is $\lceil2521.17\rceil=2522$. Applying \eqref{entera} gives
\begin{align*}
 F={}&27279(30000z-132692)+72700(90000i-30000)\\
     &+21(37500x-30000y+10000)-2522.
\end{align*}
In the augmented order the codes are $(0,1,1,5)$. After emitting the
dummy minimum the constant is $-5800497590$. For masks $1,3,5,7,13,15$
we have, in that order,
\begin{align*}
 \rho&=(818527500,817740000,819157500,818370000,787500,0),\\
 L&=(4090905000,2453850000,1639890000,1636740000,1575000,0).
\end{align*}
Only the arc from $1$ to $5$ has an extra cost, $6543000000$.
This is row $1\,140$ of the first tree in verification order.
The table gives every attempt in Lemma~\ref{regla}, with the operations
applied from left to right. We list the proper states failing
\eqref{local} among those still relevant and the letters for which
a recursive justification is required. A dash indicates failure of the
threshold test.

\begin{center}
\small
\begin{tabular}{lrrcc}
\toprule
Steps&$v_I$&$c$&States&Letters\\
\midrule
None&$2233672230$&1&$1,3$&$1,3$\\
$N_1$&$13250181690$&0&$3$&$1,3$\\
$N_1\,N_1$&$26348511690$&0&$\varnothing$&$\varnothing$\\
$N_1\,N_3$&$6997714550$&0&$\varnothing$&$\varnothing$\\
$N_3$&$-1038682770$&0&---&---\\
$T_3$&$1194989460$&1&$3$&$3$\\
$T_3\,N_3$&$-293952860$&0&---&---\\
$T_3\,T_3$&$901036600$&1&$3$&$3$\\
$T_3\,T_3\,N_3$&$2086887050$&0&$\varnothing$&$\varnothing$\\
\bottomrule
\end{tabular}
\end{center}
For first letter $3$ we need two successive full steps if the second
letter is again $3$. At the third step the difference is nonnegative
for any continuation. The seven nodes passing the threshold suffice
for all exterior words. The kernel checks this row in \code{Kernel/Box01120.lean}
as the ninth entry of the group starting at $1\,132$.

\clearpage
\appendix
\section{Rank differences and mixed volumes}\label{af}
We give the argument for the Kahn--Saks theorem \cite{kahn,ks}
used in the formal proof. Fix two distinct points $x,y$ of an
$n$-element poset. Write $N(k)$ for the number of linear extensions
with $f_y-f_x=k$. We need
\[
             N(k-1)N(k+1)\le N(k)^2 \qquad(k\ge2).
\]
Assume $N(k+1)>0$, since otherwise the assertion is immediate.
In particular $k\le n-2$. Fix an extension with $x$ before $y$.

\paragraph{Sections.}
Set $d=n-1$. For $u,t\ge0$ take the weakly order-preserving
maps $z:P\to[0,u+t]$ with $z_y=z_x+t$. Omit coordinate $y$ to
obtain a compact convex set $S(u,t)\subseteq\mathbb R^d$.
Put $K=S(1,0)$ and $L=S(0,1)$. The former contains zero. The
latter contains the indicator of the suffix starting at $y$
in the fixed extension. We claim
\[
                         S(u,t)=uK+tL .
\]
Addition gives one inclusion. For the other, split $z=a+b$ using
$b_i=\min\{t,\max\{0,z_i-z_x\}\}$. Both $b_i$ and $a_i=z_i-b_i$
are nondecreasing functions of $z_i$ with ranges in $[0,t]$ and
$[0,u]$, respectively, since $z_x\le u$. We have
$b_y-b_x=t$ and $a_y=a_x$. After dropping $y$, this gives the
required decomposition, including zero factors.

\paragraph{Volumes.}
Sort the coordinates including $y$, breaking ties in the fixed extension.
This covers $S(u,t)$ by closed chambers indexed by extensions with $x$
before $y$. Distinct chambers intersect only on a finite union of proper
affine hyperplanes. Even when $t=0$, a disagreement must involve a pair
other than $\{x,y\}$. In a chamber with $h$ points strictly between $x$
and $y$ in the extension, subtract $z_x$ from those $h$ coordinates
and $t$ from coordinates after $y$. The resulting coordinates form
two independently ordered lists in $[0,t]$ and $[0,u]$, of lengths
$h$ and $d-h$ respectively, with $x$ in the latter. The change is
an affine shear and translation of absolute determinant one. Permuting
each list partitions the corresponding box up to ties, so
\[
 \operatorname{vol}_d(uK+tL)
 =\sum_{h=0}^{d-1} N(h+1)\,\frac{u^{d-h}t^h}{(d-h)!\,h!}.
\]

\paragraph{Coefficient extraction.}
Apply $d-j$ forward unit differences in $u$ and $j$ in $t$ at the
origin. Every term with $h\ne j$ vanishes by its degree in one
variable. The result is
$d!\,V(K[d-j],L[j])=N(j+1)$, where brackets indicate multiplicity.
Apply Alexandrov--Fenchel with $d-k$ fixed copies of $K$ and $k-2$
of $L$, varying the other two arguments between $K$ and $L$.
This gives the desired inequality. The proof in
\code{GapKS.kahn_saks} uses the ordinary inequality from
Chandler's Lean formalization \cite{xtt}.

\clearpage
\begingroup\small
\noindent\textbf{Verification materials.}
The supplement at \href{https://doi.org/10.5281/zenodo.25307968}{\texttt{10.5281/zenodo.25307968}} contains the Lean sources, certificates, verification programs and instructions. See Section~\ref{pruebas} for the direct integer check.

\smallskip
\noindent\textbf{Use of generative AI.}
OpenAI Codex was used extensively to develop the arguments, formalize the proof in Lean, write the verification programs and draft the manuscript.

\endgroup

\end{document}